\documentclass[11pt]{amsart}

\usepackage[utf8]{inputenc}
\usepackage[T1]{fontenc}
\usepackage{lmodern}
\usepackage{microtype}
\usepackage[margin=2.7cm]{geometry}
\usepackage{amsmath,amssymb,amsthm,mathtools}
\usepackage{enumitem}
\usepackage{booktabs}
\usepackage{hyperref}
\usepackage{xcolor}
\hypersetup{colorlinks=true,linkcolor=blue!45!black,citecolor=blue!45!black,urlcolor=blue!45!black,
  pdftitle={Semi-Fredholm stability under coupling: boundary conditions, transport operators and operator matrices},pdfauthor={Abdelhalim Azzouz}}

\theoremstyle{plain}
\newtheorem{theorem}{Theorem}[section]
\newtheorem{proposition}[theorem]{Proposition}
\newtheorem{lemma}[theorem]{Lemma}
\newtheorem{corollary}[theorem]{Corollary}
\newtheorem{mainthm}{Theorem}

\theoremstyle{definition}

\newtheorem{remark}[theorem]{Remark}
\newtheorem{example}[theorem]{Example}
\newtheorem{problem}[theorem]{Problem}
\numberwithin{equation}{section}

\newcommand{\cL}{\mathcal L}
\newcommand{\calA}{\mathcal A}
\newcommand{\Dmax}{D_{\max}}
\newcommand{\Tmax}{T_{\max}}
\newcommand{\Ran}{\operatorname{Ran}}
\newcommand{\codim}{\operatorname{codim}}
\newcommand{\dist}{\operatorname{dist}}
\newcommand{\mE}{m_{\mathrm e}}
\newcommand{\sess}{\sigma_{\mathrm{ess}}}
\renewcommand{\Re}{\operatorname{Re}}

\begin{document}

\title[Semi-Fredholm stability under coupling]{Semi-Fredholm stability under coupling:\\ boundary conditions, transport operators\\ and operator matrices}

\author{Abdelhalim Azzouz}
\address{Department of Mathematics, Faculty of Sciences, University Salhi Ahmed of Naama, Naama 45000, Algeria}
\email{abdelhalim.azzouz.cus@gmail.com}


\date{3 October 2026}

\begin{abstract}
For a closed operator $T$ we study the semi-Fredholm radius $r_+(T)$, the infimum of the norms of the bounded perturbations that destroy the upper semi-Fredholm property, for realizations of a maximal operator under boundary or coupling conditions. Finitely many conditions do not change $r_+$; they only shift the index. For conditions of infinite rank we prove an exact reduction to a characteristic operator acting on the boundary space, with explicit two-sided bounds for $r_+$. For vector-valued transport in $L^2(0,1;H)$ with an operator boundary condition $f(0)=\Psi f(1)$, $H$ an infinite-dimensional Hilbert space, we obtain
\[
\frac{\varphi(\Re\lambda)}{4(1+\|\Psi\|)}\,\mE(I-e^\lambda\Psi)\ \le\ r_+(\lambda-A_\Psi)\ \le\ \varphi(\Re\lambda)\,\mE(I-e^\lambda\Psi),\qquad \varphi(a)=\frac{2a}{e^a-1},\ \varphi(0)=2,
\]
where $\mE$ is the essential minimum modulus, and an exact formula when $\Psi$ is an isometry. Bounded off-diagonal entries act only through their monodromy, and the matrix is then similar to a pure boundary coupling. We also prove an exponential spectral mapping theorem for the semi-Fredholm and Fredholm essential spectra and for the index, and a realization theorem: for the fixed differential expression $\frac d{dx}$, the boundary coupling alone produces, as Wolf essential spectrum, every closed $2i\pi$-periodic set whose real part is bounded below, together with every admissible index function. For a $2\times2$ model, the essential spectrum of the coupled matrix equals that of the decoupled entries if and only if the product of the two coupling operators is a Riesz operator. Finally, for bounded upper-triangular matrices $\begin{psmallmatrix}A&C\\0&B\end{psmallmatrix}$ on Hilbert spaces we compute exactly the largest semi-Fredholm radius obtainable with a coupling $C$ of norm at most $t$, namely $\min\{\mE(A),(t^2+\mE(B)^2)^{1/2}\}$ when $A$ has a cokernel of infinite dimension, and describe the intersection of the upper semi-Fredholm $\varepsilon$-pseudospectra of all completions.
\end{abstract}

\maketitle

\section{Introduction}\label{sec:intro}

Operator matrices whose entries are unbounded and whose domain is not a product of the domains of the entries arise in boundary value problems, transport and population equations, and flows on networks \cite{KS05,MS07,Dor08}. They were introduced in the framework of semigroups by Nagel \cite{Nag89,Nag90} and Engel \cite{Eng99}, and perturbations of boundary conditions go back to Greiner \cite{Gre87}; see also \cite{EN00,ABE14}. In such matrices the coupling between the components may sit entirely in the domain, while the entries themselves are diagonal. The essential spectra of these operators have been studied extensively (see \cite{Jer15,MDJ06,JMW09,BMW19} and the references therein), and the essential pseudospectra of transport operators were located in \cite{AJ13,Jer18}. In this paper we ask how far such a realization is from losing the semi-Fredholm property, and how this distance depends on the coupling.

Let $X,Y$ be Banach spaces and $T\colon D(T)\subset X\to Y$ a closed operator. We measure perturbations in $\cL(X,Y)$, as in the definition of pseudospectra, and set
\[
r_+(T)=\inf\{\|D\|:\ D\in\cL(X,Y),\ T-D\notin\Phi_+\}.
\]
Up to the set where $\lambda-A$ is Fredholm of positive index, the sublevel sets of $\lambda\mapsto r_+(\lambda-A)$ are the essential approximate pseudospectra of $A$ (Lemma~\ref{lem:sublevel}). Throughout, $\Tmax\colon\Dmax\to Y$ is a closed ``maximal'' operator and $T=\Tmax|_{\ker\Gamma}$ is the realization defined by a boundary or coupling map $\Gamma\colon\Dmax\to Z$, continuous for the graph norm.

We first consider couplings of finite rank. The following statement is classical in principle (compare \cite[Sect.~IV.5]{Kat}).

\begin{mainthm}[Rigidity]\label{thmA}
If $\Gamma$ has finite rank $k$, then for every $D\in\cL(X,Y)$, $T-D\in\Phi_+$ if and only if $\Tmax-D\in\Phi_+$, and then $i(T-D)=i(\Tmax-D)-k$ (with $-\infty-k=-\infty$). In particular $r_+(T)=r_+(\Tmax)$.
\end{mainthm}

The relevant couplings therefore have infinite rank. Assume that $\Tmax$ is surjective with a right inverse $R$ bounded for the graph norm, that $\Gamma$ is surjective, and that $E\colon K\to\ker\Tmax$ is a bounded bijection. The \emph{characteristic operator} is $\Gamma_K=\Gamma E\in\cL(K,Z)$.

\begin{mainthm}[Boundary reduction]\label{thmB}
$T\in\Phi_\pm$ if and only if $\Gamma_K\in\Phi_\pm$, with the same nullity, defect and index. Moreover,
\[
\frac{\nu(\Gamma_K)}{\|R\|\,\nu(\Gamma_K)+\|E\|\,\|\Gamma R\|}\ \le\ r_+(T)\ \le\ \|\Tmax\Lambda\|\,\|Q\|\;d_+(\Gamma_K)
\]
for every $\Lambda\in\cL(Z,\Dmax)$ (graph norm on $\Dmax$) with $\Gamma\Lambda=I_Z$ and every $Q\in\cL(X,K)$ with $QE=I_K$ and $Q\Lambda=0$. Here $\|R\|$ is the norm of $R$ from $Y$ to $X$, and $\nu\le d_+$ are the operational quantities of Section~\ref{sec:prelim}.
\end{mainthm}

The model case is the transport operator $A_\Psi f=f'$ on $L^p(0,1;H)$ with $f(0)=\Psi f(1)$, where $\Psi\in\cL(H)$; its characteristic operator is $\Delta_\lambda=I-e^\lambda\Psi$. Choosing the data of Theorem~\ref{thmB} according to the sign of $\Re\lambda$ gives, for $p=2$ and $H$ a Hilbert space, bounds whose ratio is bounded independently of $\lambda$, and an exact value for isometric couplings. Here $\mE(S)=\inf\sess(|S|)$ is the essential minimum modulus \cite{Bou81}.

\begin{mainthm}[Two-sided bounds and exact values]\label{thmC}
Let $H$ be an infinite-dimensional Hilbert space and let $A_\Psi$ act in $L^2(0,1;H)$. Then
\[
\frac{\varphi(\Re\lambda)}{4(1+\|\Psi\|)}\,\mE(\Delta_\lambda)\ \le\ r_+(\lambda-A_\Psi)\ \le\ \varphi(\Re\lambda)\,\mE(\Delta_\lambda),\qquad\varphi(a)=\frac{2a}{e^a-1},\ \varphi(0)=2.
\]
If $\Psi$ is an isometry, then $r_+(\lambda-A_\Psi)=F_{\Re\lambda}(\mE(\Delta_\lambda))$ for an explicit increasing function $F_a$ (see \eqref{eq:Fa}); if moreover $\Psi$ is not unitary, $r_+(\lambda-A_\Psi)=|\Re\lambda|$.
\end{mainthm}

Theorem~\ref{thmC} applies to the $2\times2$ matrix $\operatorname{diag}(\frac d{dx},\frac d{dx})$ coupled only through $f(0)=\alpha g(1)$, $g(0)=\beta f(1)$. With $\alpha=\beta=I$ the essential approximate $\varepsilon$-pseudospectrum is the $\varepsilon$-neighbourhood of $i\pi\mathbb Z$; with $\alpha$ the unilateral shift and $\beta=I$ it is the strip $|\Re\lambda|<\varepsilon$ (Corollary~\ref{cor:exacts}). Both matrices have the same entries and differ only in their domains.

Off-diagonal entries are handled by a gauge transformation. For $A_{\Psi,M}f=f'+Mf$ with $M\in C([0,1];\cL(H))$, let $\Omega$ solve $\Omega'=-M\Omega$, $\Omega(0)=I$.

\begin{mainthm}[Interior coupling]\label{thmD}
$\lambda-A_{\Psi,M}$ is similar to $\lambda-A_{\Psi\Omega(1)}$ through multiplication by $\Omega$. Hence $\lambda-A_{\Psi,M}\in\Phi_\pm$ if and only if $I-e^\lambda\Psi\Omega(1)\in\Phi_\pm$, with the same index, and the bounds of Theorem~\ref{thm:transport} and Theorem~\ref{thmC} hold for $A_{\Psi,M}$ with $\Psi$ replaced by $\Psi\Omega(1)$, up to a factor $\kappa_M\le\exp(2\int_0^1\|M\|)$. If $H$ is a Hilbert space and $M$ is skew-adjoint, then $\kappa_M=1$; if moreover $p=2$, $\dim H=\infty$ and $\Psi$ is an isometry, the exact formula of Theorem~\ref{thmC} holds with $\Psi\Omega(1)$.
\end{mainthm}

With the domain of the identity coupling fixed, the off-diagonal entries $B=C=\tau I$ move the essential spectrum to discrete subsets of the lines $\Re\lambda=\pm\tau$ (Example~\ref{ex:interior}), while $B=-C=\tau I$ leave it unchanged (Remark~\ref{rem:skew}).

By Theorems~\ref{thmB} and~\ref{thmD}, $\lambda-A_{\Psi,M}$ is semi-Fredholm exactly when $e^{-\lambda}-\Psi\Omega(1)$ is, with the same index. The spectral form of this correspondence is known for first-order operators with operator boundary conditions and for flows in networks \cite{GG91,KS05,MS07,Dor08,Dob22}. Using the Brown--Douglas--Fillmore theory \cite{BDF73,BDF77}, we show that, in a Hilbert space, it is onto.

\begin{mainthm}[Exponential spectral mapping and realization]\label{thmE}
Let $H$ be a Banach space. For every $\Psi$ and $M$, the upper and lower semi-Fredholm, the Wolf, the essential approximate and the Weyl spectra of $A_{\Psi,M}$ are the preimages under $\lambda\mapsto e^{-\lambda}$ of the corresponding spectra of $\Psi\Omega(1)$, and $i(\lambda-A_{\Psi,M})=i(e^{-\lambda}-\Psi\Omega(1))$. Consequently the Wolf essential spectrum $\Sigma=\sigma_{\mathrm e}(A_{\Psi,M})$ is closed, satisfies $\Sigma+2i\pi=\Sigma$ and $\inf_\Sigma\Re\lambda>-\infty$, and the index $n$ is a locally constant $2i\pi$-periodic function on $\mathbb C\setminus\Sigma$ vanishing on the component that contains a left half-plane. Conversely, if $H$ is a separable infinite-dimensional Hilbert space, every such pair $(\Sigma,n)$ is realized by a pure boundary coupling: there is an essentially normal $\Psi\in\cL(H)$ such that the upper and lower semi-Fredholm and the Wolf essential spectra of $A_\Psi$ equal $\Sigma$ and $i(\lambda-A_\Psi)=n(\lambda)$ for $\lambda\notin\Sigma$.
\end{mainthm}

For the matrix $\operatorname{diag}(\frac d{dx},\frac d{dx})$ with fixed entries, varying a single coupling operator in the domain therefore realizes every admissible pair of essential spectrum and index (Corollary~\ref{cor:entries}). For the same model, the essential spectrum of the coupled matrix equals that of the decoupled entries if and only if the product of the coupling operators is Riesz (Corollary~\ref{cor:decoupling}).

The same compensation mechanism occurs for bounded upper-triangular matrices $\mathcal M_C=\begin{psmallmatrix}A&C\\0&B\end{psmallmatrix}$ on separable Hilbert spaces $\mathcal H_1\oplus\mathcal H_2$, where $C$ may compensate the cokernel of $A$ against the kernel of $B$. Whether some $C$ makes $\mathcal M_C$ upper semi-Fredholm is a known completion problem; we determine how large the radius can be made.

\begin{mainthm}[Optimal compensation]\label{thmF}
Let $\dim\mathcal H_2=\infty$ and $t\ge0$. Then $\sup_{\|C\|\le t}r_+(\mathcal M_C)$ is attained and equals $\min\{\mE(A),(t^2+\mE(B)^2)^{1/2}\}$ if $\dim R(A)^\perp=\infty$, and $\min\{\mE(A),\mE(B)\}$ if $\dim R(A)^\perp<\infty$. Consequently the intersection of the upper semi-Fredholm $\varepsilon$-pseudospectra $\{\lambda:\ r_+(\lambda-\mathcal M_C)<\varepsilon\}$ over all completions with $\|C\|\le t$ is given by an explicit formula (Corollary~\ref{cor:completions}).
\end{mainthm}

The paper is organized in seven sections. Section~\ref{sec:prelim} collects the tools. Section~\ref{sec:rigid} establishes finite-rank rigidity and the reduction to the boundary space. Section~\ref{sec:transport} treats vector-valued transport and the $2\times2$ boundary-coupled systems. Section~\ref{sec:triangular} develops the quantitative results, namely optimal compensation for bounded upper-triangular matrices and two-sided bounds and exact values of the radius for transport operators. Section~\ref{sec:interior} treats interior coupling, exponential spectral mapping and realization. Finally, Section~\ref{sec:applications} gives two network models and records the open problems.

\subsection*{Relation to previous work}
The spectra of upper-triangular operator matrices and their completions have been studied extensively; see \cite{DP94,HLL00,Lee00,HL01,Djo02,CGM06,ZW12} and the references therein. These works characterize, for fixed $A$ and $B$, the spectra and essential spectra that persist for every coupling $C$. Theorem~\ref{thmF} and Corollary~\ref{cor:completions} give the corresponding quantitative statements for the upper semi-Fredholm radius and the upper semi-Fredholm pseudospectra; we have not found them in the literature.

The qualitative part of Theorem~\ref{thmB} belongs to a well-established circle of ideas. Greiner \cite{Gre87} characterized the spectrum of a generator with perturbed boundary conditions through an operator on the boundary space. Grubb \cite{Gru68} and Brown, Grubb and Wood \cite{BGW09} related Fredholm properties of closed extensions of adjoint pairs to operators on boundary spaces, and Brown, Marletta, Naboko and Wood \cite{BMNW08} developed boundary triplets and $M$-functions for non-self-adjoint operators and block operator matrices; for the self-adjoint theory of boundary triplets and Weyl functions see \cite{DM91,BHS20}. In transport theory, operators of the form $I-M_\lambda H$ describe resolvents and essential spectra \cite{LD00,LD01}, and two-group transport operators with general boundary conditions were treated as block operator matrices in \cite{MDJ06,JMW09}. Nagel \cite{Nag90} described the spectrum of operator matrices whose domain is defined by coupling relations, and Belghith, Moalla and Walha \cite{BMW19} proved that their essential spectra are the union of those of the decoupled diagonal entries when the coupling is a Fredholm perturbation; in their transport application the boundary operators are compact, weakly compact or strictly singular. Corollary~\ref{cor:decoupling} shows that, for the model of Section~\ref{sec:schur}, this decoupling formula holds if and only if the product of the coupling operators is Riesz.

The spectral correspondence $\lambda\in\sigma(A_\Psi)\Leftrightarrow e^{-\lambda}\in\sigma(\Psi)$ is known for first-order operators with operator boundary conditions \cite{GG91} and for flows in finite and infinite networks \cite{KS05,MS07,Dor08,Dob22,EKF22}; its Fredholm version, Theorem~\ref{thm:expmap}, follows from the boundary reduction. Prescribed spectra in a gap have been realized by self-adjoint extensions of symmetric operators \cite{BNW93,BMN02,ABMN05}, and self-adjoint differential operators with prescribed spectral properties were constructed in \cite{BK22}. We have not found in the literature a realization result of the type of Theorem~\ref{thm:realization}, which concerns non-self-adjoint realizations and includes the index.

For bounded operators, the distance to the complement of $\Phi_+$ and the related operational quantities were studied by Schechter \cite{Sch72}, Zem\'anek \cite{Zem84}, Bouldin \cite{Bou81}, Gonz\'alez \cite{Gon95} and Gonz\'alez and Martin\'on \cite{GM12}; Lemma~\ref{lem:mazur} is a standard consequence of this theory. To our knowledge, the two-sided bounds of Theorems~\ref{thmB} and~\ref{thmD}, and the bounds of Theorem~\ref{thmC}, whose ratio is bounded uniformly in $\lambda$, are new.

\section{Preliminaries}\label{sec:prelim}

\subsection{Radii and pseudospectra}
For a closed operator $T\colon D(T)\subset X\to Y$, $\Phi_+$ (resp.\ $\Phi_-$) denotes the class of closed operators with closed range and finite-dimensional kernel (resp.\ closed range of finite codimension), and $i(T)=\dim\ker T-\codim\Ran T$. For $D\in\cL(X,Y)$, $T-D$ with domain $D(T)$ is closed. We write $\|x\|_T=\|x\|+\|Tx\|$ for the graph norm. Besides $r_+$ we use
\[
\rho_+(T)=\inf\{\|D\|:\ D\in\cL(X,Y),\ T-D\notin\Phi_+^-\},\qquad\Phi_+^-=\{S\in\Phi_+:\ i(S)\le0\},
\]
and, for $A$ closed in $X$, $\sigma_{\mathrm{eap}}(A)=\{\lambda:\lambda-A\notin\Phi_+^-\}$ and $\sigma_{\mathrm{eap},\varepsilon}(A)=\bigcup_{D\in\cL(X),\,\|D\|<\varepsilon}\sigma_{\mathrm{eap}}(A+D)$.

\begin{remark}
Measuring perturbations in the graph norm of the domain would not be intrinsic: the graph norm depends on the operator, and equivalent graph norms give different radii. Measuring them in $\cL(X,Y)$ is the convention of pseudospectral theory, and it is the convention used below.
\end{remark}

\begin{lemma}\label{lem:sublevel}
For $A$ closed in $X$ and $\varepsilon>0$,
\[
\sigma_{\mathrm{eap},\varepsilon}(A)=\{\lambda:\ \rho_+(\lambda-A)<\varepsilon\}=\Sigma_+(A)\cup\{\lambda:\ r_+(\lambda-A)<\varepsilon\},
\]
where $\Sigma_+(A)$ is the set of $\lambda$ for which $\lambda-A$ is Fredholm with positive index.
\end{lemma}
\begin{proof}
The first equality is the definition. If $\lambda-A\notin\Phi_+$, then $r_+(\lambda-A)=0<\varepsilon$. If $\lambda-A\in\Phi_+$ and $\|D\|<r_+(\lambda-A)$, then $\lambda-A-sD\in\Phi_+$ for $s\in[0,1]$; by the stability of the index \cite[Thm.~IV.5.22]{Kat}, $s\mapsto i(\lambda-A-sD)$ is locally constant on $[0,1]$, hence constant. Hence $\rho_+(\lambda-A)=r_+(\lambda-A)$ if $\lambda-A\in\Phi_+^-$ and $\rho_+(\lambda-A)=0$ otherwise. If $\lambda-A\in\Phi_+$ has positive index, the index is finite and $\lambda-A$ is Fredholm.
\end{proof}

\begin{proposition}[Metric stability of the semi-Fredholm radius]\label{prop:lipschitz-radius}
Let $T\colon D(T)\subset X\to Y$ be closed and let $B,C\in\cL(X,Y)$. Then
\[
\bigl|r_+(T-B)-r_+(T-C)\bigr|\le \|B-C\|.
\]
Here both radii are simultaneously finite or infinite, and the inequality is read as $0\le0$ in the second case. In particular, $B\mapsto r_+(T-B)$ is $1$-Lipschitz on $\cL(X,Y)$. If $X,Y$ are Hilbert spaces and $D(T)$ is dense, the same statement reads
\[
\bigl|\mE(T-B)-\mE(T-C)\bigr|\le \|B-C\|.
\]
\end{proposition}
\begin{proof}
Put $\delta=\|B-C\|$. If $D\in\cL(X,Y)$ and $(T-C)-D\notin\Phi_+$, then
\[
(T-B)-\bigl(D+C-B\bigr)=(T-C)-D\notin\Phi_+,
\]
and $\|D+C-B\|\le\|D\|+\delta$. Taking the infimum over such $D$ gives
$r_+(T-B)\le r_+(T-C)+\delta$. Interchanging $B$ and $C$ proves the claim. The Hilbert-space formulation follows from Lemma~\ref{lem:hilbert}.
\end{proof}

\subsection{Operational quantities}
For $S\in\cL(E,F)$ we set
\[
\nu(S)=\sup_{\substack{M\subset E\ \text{closed}\\ \codim M<\infty}}\ \inf_{x\in M,\ \|x\|=1}\|Sx\|,\qquad
d_+(S)=\dist\bigl(S,\cL(E,F)\setminus\Phi_+\bigr)=r_+(S).
\]
These quantities go back to Schechter \cite{Sch72}; see also \cite{Gon95}. When $E$ and $F$ are Hilbert spaces, both coincide with the essential minimum modulus $\mE(S)=\inf\sess(|S|)$ of Bouldin \cite{Bou81} (Lemma~\ref{lem:hilbert} below gives $d_+=\mE$, and $\nu=\mE$ follows from the spectral theorem for $|S|$).

\begin{lemma}\label{lem:mazur}
Let $S\in\cL(E,F)$.
\begin{enumerate}[label=(\alph*)]
\item If $S\notin\Phi_+$ and $\delta>0$, there is $K_\delta\in\cL(E,F)$ with $\|K_\delta\|<\delta$ and $\dim\ker(S-K_\delta)=\infty$.
\item Consequently $d_+(S)=\inf\{\|G\|:\ \dim\ker(S-G)=\infty\}$.
\item $\nu(S)\le d_+(S)$.
\end{enumerate}
\end{lemma}
\begin{proof}
(a) If $\ker S$ is infinite-dimensional, take $K_\delta=0$. Otherwise $S$ is bounded below on no closed subspace $W$ of finite codimension: if it were, $\Ran S=S(W)+S(F_1)$, with $F_1$ a finite-dimensional complement of $W$, would be closed and $S\in\Phi_+$.

\emph{Mazur's procedure.} If $F_0\subset E$ is finite-dimensional, there is a closed subspace $W$ of finite codimension such that $\|y\|\le2\|y+w\|$ for $y\in F_0$ and $w\in W$: take a $\frac12$-net $z_1,\dots,z_m$ of the unit sphere of $F_0$, norm-one functionals $f_i$ with $f_i(z_i)=1$, and $W=\bigcap_i\ker f_i$; for a unit vector $y\in F_0$ with $\|y-z_i\|\le\frac12$ we get $\|y+w\|\ge|f_i(y)|\ge\frac12$.

We construct unit vectors $x_n$ and subspaces $W_1=E\supset W_2\supset\cdots$ of finite codimension: $W_n=W\cap W_{n-1}$, where $W$ is given by Mazur's procedure for $F_0=\operatorname{span}\{x_1,\dots,x_{n-1}\}$, and $x_n\in W_n$ satisfies $\|Sx_n\|<\delta2^{-n-2}$. Since $x_{m+1},\dots,x_n\in W_{m+1}$, we have $\|\sum_{k\le m}a_kx_k\|\le2\|\sum_{k\le n}a_kx_k\|$ for $m<n$; thus $(x_n)$ is a basic sequence with constant at most $2$, and its biorthogonal functionals have norm at most $4$ on $[x_n]$. Extend them by Hahn--Banach to $f_n\in E^*$ with $\|f_n\|\le4$ and $f_n(x_m)=\delta_{nm}$. Then $K_\delta=\sum_nf_n\otimes Sx_n$ satisfies $\|K_\delta\|\le\sum_n4\|Sx_n\|<\sum_n4\delta2^{-n-2}=\delta$ and $(S-K_\delta)x_m=0$ for all $m$.

(b) An operator with infinite-dimensional kernel is not in $\Phi_+$, which gives ``$\le$''. Conversely, if $\|G_0\|<\eta$ and $S-G_0\notin\Phi_+$, apply (a) to $S-G_0$ with $\delta=\eta-\|G_0\|$ and put $G=G_0+K_\delta$; then $\|G\|<\eta$ and $\dim\ker(S-G)=\infty$.

(c) Let $M$ have finite codimension with $\|Sx\|\ge c\|x\|$ on $M$, and let $\dim\ker(S-G)=\infty$. Then $\ker(S-G)\cap M\ne\{0\}$, and for a unit vector $x$ in this intersection $c\le\|Sx\|=\|Gx\|\le\|G\|$. Conclude by (b).
\end{proof}

\begin{lemma}\label{lem:minor}
Let $T\colon D(T)\subset X\to Y$ be closed and let $M\subset D(T)$ be closed for the graph norm, of finite codimension in $D(T)$, with $\|Tx\|\ge c\|x\|$ for $x\in M$. Then $T-D\in\Phi_+$ whenever $\|D\|<c$. In particular $r_+(T)\ge c$.
\end{lemma}
\begin{proof}
For $x\in M$, $\|(T-D)x\|\ge(c-\|D\|)\|x\|$, so $\ker(T-D)\cap M=\{0\}$ and $\dim\ker(T-D)\le\codim M$. If $(T-D)x_n\to y$ with $x_n\in M$, then $(x_n)$ is Cauchy in $X$; since $\|T(x_n-x_m)\|\le\|(T-D)(x_n-x_m)\|+\|D\|\,\|x_n-x_m\|$, it is also Cauchy for the graph norm, and its limit $x$ lies in $M$ with $(T-D)x=y$. Thus $(T-D)(M)$ is closed, and so is $\Ran(T-D)=(T-D)(M)+(T-D)(F)$ with $F$ a finite-dimensional complement of $M$ in $D(T)$.
\end{proof}

\subsection{The Hilbert space case}
\begin{lemma}\label{lem:hilbert}
Let $X,Y$ be Hilbert spaces and $T\colon D(T)\subset X\to Y$ closed and densely defined. Then $r_+(T)=\mE(T):=\inf\sess(|T|)$, where $|T|=(T^*T)^{1/2}$ and $\inf\emptyset=+\infty$. If $T=T_1\oplus T_2$ is an orthogonal sum, then $r_+(T)=\min\{r_+(T_1),r_+(T_2)\}$.
\end{lemma}
\begin{proof}
We have $D(|T|)=D(T)$ and $\||T|x\|=\|Tx\|$. Let $\mathsf E$ be the spectral measure of $|T|$ and $m=\mE(T)$. For $0<\eta<m$, the spectrum of $|T|$ in $[0,m-\eta]$ consists of finitely many eigenvalues of finite multiplicity, so $\mathsf E([0,m-\eta))$ has finite rank and range in $D(T)$. The subspace $M=D(T)\cap\Ran\mathsf E([m-\eta,\infty))$ is closed for the graph norm, has finite codimension in $D(T)$, and $\|Tx\|\ge(m-\eta)\|x\|$ on $M$; Lemma~\ref{lem:minor} gives $r_+(T)\ge m-\eta$. Conversely, if $m<\infty$ and $\eta>0$, $P=\mathsf E((m-\eta,m+\eta))$ has infinite rank and range in $D(T)$, and $D=TP$ is bounded with $\|D\|\le m+\eta$. For $x\in D(T)$, $(T-D)x=T(I-P)x$, so $\Ran P\subset\ker(T-D)$ and $T-D\notin\Phi_+$. Hence $r_+(T)=m$. For an orthogonal sum, $|T|=|T_1|\oplus|T_2|$, and a spectral projection of $|T|$ has infinite rank if and only if one of the corresponding projections does; hence $\sess(|T|)=\sess(|T_1|)\cup\sess(|T_2|)$.
\end{proof}

\begin{lemma}\label{lem:normal}
Let $N$ be a bounded normal operator on a Hilbert space and $f$ continuous on $\sigma(N)$. Then $\sess(f(N))=f(\sess(N))$. In particular $\mE(N)=\dist(0,\sess(N))$.
\end{lemma}
\begin{proof}
For a normal operator with spectral measure $\mathsf E$, $z\in\sess(N)$ if and only if $\mathsf E(B(z,\varepsilon))$ has infinite rank for every $\varepsilon>0$. If $z\in\sess(N)$ and $\varepsilon>0$, continuity of $f$ gives $\delta>0$ with $B(z,\delta)\cap\sigma(N)\subset f^{-1}(B(f(z),\varepsilon))$, so $f(z)\in\sess(f(N))$. Conversely, let $s\in\sess(f(N))$. The compact sets $K_n=\sigma(N)\cap f^{-1}(\overline B(s,1/n))$ carry spectral projections of infinite rank; covering $K_n$ by finitely many balls of radius $1/n$, we find $z_n\in K_n$ with $\mathsf E(B(z_n,1/n))$ of infinite rank, and every cluster point $z$ of $(z_n)$ lies in $\sess(N)$ and satisfies $f(z)=s$. Apply this to $f(z)=|z|$ for the last assertion.
\end{proof}

\section{Rigidity and boundary reduction}\label{sec:rigid}

\subsection{Finite-rank couplings}

Let $\Tmax\colon\Dmax\subset X\to Y$ be closed and let $\Gamma\colon\Dmax\to Z$ be linear, continuous for the graph norm, of finite rank $k$. Put $T_\Gamma=\Tmax|_{\ker\Gamma}$, the realization with $k$ independent boundary or coupling conditions.

\begin{theorem}[Rigidity]\label{thm:rigid}
For every $D\in\cL(X,Y)$:
\begin{enumerate}[label=(\roman*)]
\item $T_\Gamma-D\in\Phi_+$ if and only if $\Tmax-D\in\Phi_+$;
\item in this case $i(T_\Gamma-D)=i(\Tmax-D)-k$ (with $-\infty-k=-\infty$).
\end{enumerate}
Consequently $r_+(T_\Gamma)=r_+(\Tmax)$.
\end{theorem}
\begin{proof}
Equip $\Dmax$ with the graph norm; $S=\Tmax-D$ becomes a bounded operator $\Dmax\to Y$, and $S\in\Phi_+$ in the sense of closed operators if and only if it is so as a bounded operator (same kernel and range). The subspace $W=\ker\Gamma$ is closed of codimension $k$.

If $S\in\Phi_+$, then $\ker S|_W\subset\ker S$ is finite-dimensional, and $S(W)=S(W+\ker S)$ is closed, since $W+\ker S$ is closed and $S$ maps a closed complement of $\ker S$ isomorphically onto $\Ran S$. Conversely, if $S|_W\in\Phi_+$, then $\dim\ker S\le\dim\ker S|_W+k<\infty$ and $\Ran S=S(W)+S(F)$ with $\dim F=k$ is closed. For the index, $S|_W=S\circ J$ where the inclusion $J\colon W\to\Dmax$ is Fredholm of index $-k$, and the product formula gives $i(S|_W)=i(S)-k$ \cite[Sect.~IV.5]{Kat}.
\end{proof}

\begin{corollary}\label{cor:rigid}
Let $\calA_{\max}$ be closed in $X$, $\Gamma\colon D(\calA_{\max})\to Z$ continuous for the graph norm with $\operatorname{rank}\Gamma=k<\infty$, and $\calA_\Gamma=\calA_{\max}|_{\ker\Gamma}$. Then
\[
\sigma_{\mathrm{eap},\varepsilon}(\calA_\Gamma)=\{\lambda:\ r_+(\lambda-\calA_{\max})<\varepsilon\}\cup\{\lambda:\ \lambda-\calA_{\max}\ \text{is Fredholm of index}>k\}.
\]
This set depends on $\Gamma$ only through $k$.
\end{corollary}
\begin{proof}
Lemma~\ref{lem:sublevel} and Theorem~\ref{thm:rigid}.
\end{proof}

\begin{proposition}\label{prop:compact}
If the embedding of $(\Dmax,\|\cdot\|_{\Tmax})$ into $X$ is compact, then for every $D\in\cL(X,Y)$ the operators $\Tmax-D$ and $\Tmax$ have the same membership in $\Phi_+$ and the same index. Hence $r_+(\Tmax)\in\{0,\infty\}$, and the same holds for every restriction of $\Tmax$ to a subspace closed for the graph norm, in particular for every $T_\Gamma$ with $\Gamma$ continuous for the graph norm.
\end{proposition}
\begin{proof}
Restricted to $\Dmax$, $D$ equals $D\circ\iota$ with $\iota$ compact; this is a compact perturbation of the bounded operator $\Tmax\colon\Dmax\to Y$, which preserves $\Phi_+$ and the index \cite[Sect.~IV.5]{Kat}.
\end{proof}

\begin{remark}
Theorem~\ref{thm:rigid} shows that two operator matrices with the same entries on their maximal domains, differing by finitely many coupling conditions, cannot be distinguished by $r_+$: the domain only shifts the index. Proposition~\ref{prop:compact} shows that scalar models on a bounded interval, such as $f'$ on $L^p(0,1)$ with $\Dmax=W^{1,p}(0,1)$, are degenerate. For second-order elliptic operators on a smooth bounded domain the maximal domain contains all harmonic functions and its embedding is not compact; but the usual regular realizations (Dirichlet, Neumann, or more generally Lopatinski\u{\i}--Shapiro conditions) have domains contained in $H^2$ \cite{LM72}, and Proposition~\ref{prop:compact}, applied to the realization itself in place of $\Tmax$, shows that they are degenerate. These conditions already have infinite rank. Non-degenerate examples therefore require couplings of infinite rank whose domain does not embed compactly into $X$; the transport operators of Section~\ref{sec:transport} are of this kind.
\end{remark}

\subsection{Exact reduction to the boundary space}\label{sec:reduction}

Let $X,Y,Z,K$ be Banach spaces, and let $\Tmax\colon\Dmax\subset X\to Y$ be a closed operator. We assume:
\begin{enumerate}[label=(A\arabic*)]
\item $\Tmax$ is surjective and has a right inverse $R\colon Y\to\Dmax$, bounded for the graph norm, with $\Tmax R=I_Y$ (for surjective $\Tmax$ this is equivalent to $\ker\Tmax$ being complemented in $\Dmax$);
\item $\Gamma\colon\Dmax\to Z$ is continuous for the graph norm and surjective;
\item $E\colon K\to N:=\ker\Tmax$ is a bounded linear bijection.
\end{enumerate}
Let $T=\Tmax|_{\ker\Gamma}$ and $\Gamma_K=\Gamma E\in\cL(K,Z)$, the \emph{characteristic operator}. On $N$ the graph norm coincides with the norm of $X$, so $E$ is an isomorphism onto $N$ and $\Gamma_K$ is bounded.

\begin{theorem}\label{thm:qual}
Assume that $\Tmax$ is surjective and that \textup{(A2)} and \textup{(A3)} hold. Then $\ker T=E(\ker\Gamma_K)$, $\Ran T$ is closed if and only if $\Ran\Gamma_K$ is closed, and $\codim\Ran T=\codim\Ran\Gamma_K$. In particular $T\in\Phi_\pm$ if and only if $\Gamma_K\in\Phi_\pm$, with the same nullity, defect and index.
\end{theorem}
\begin{proof}
\emph{Kernel.} $\ker T=N\cap\ker\Gamma=E(\ker\Gamma E)$.

\emph{Range.} $\Tmax\colon\Dmax\to Y$ is surjective with kernel $N$, hence induces an isomorphism $\Dmax/N\cong Y$ by the open mapping theorem. Under this isomorphism $\Ran T=\Tmax(\ker\Gamma)$ corresponds to $(\ker\Gamma+N)/N$. Therefore $\Ran T$ is closed if and only if $\ker\Gamma+N$ is closed in $\Dmax$, and $\codim_Y\Ran T=\codim_{\Dmax}(\ker\Gamma+N)$. Likewise $\Gamma$ induces an isomorphism $\Dmax/\ker\Gamma\cong Z$ under which $(\ker\Gamma+N)/\ker\Gamma$ corresponds to $\Gamma(N)=\Ran\Gamma_K$. Hence $\ker\Gamma+N$ is closed if and only if $\Ran\Gamma_K$ is, and $\codim_{\Dmax}(\ker\Gamma+N)=\codim_Z\Ran\Gamma_K$.
\end{proof}

\begin{theorem}[Lower bound]\label{thm:minor}
Under \textup{(A1)--(A3)},
\[
r_+(T)\ \ge\ \frac{\nu(\Gamma_K)}{\|R\|\,\nu(\Gamma_K)+\|E\|\,\|\Gamma R\|},
\]
where $\|R\|$ denotes the norm of $R$ as an operator from $Y$ to $X$.
\end{theorem}
\begin{proof}
We may assume $\nu=\nu(\Gamma_K)>0$. If $\dim K<\infty$, then $\nu=+\infty$; taking $M_0=\{0\}$ in the argument below gives $\|f\|\le\|R\|\,\|Tf\|$ on a subspace of finite codimension, hence $r_+(T)\ge1/\|R\|$, which is the bound read with $\nu=\infty$. Otherwise, let $0<\eta<\nu$ and let $M_0\subset K$ be closed of finite codimension with $\|\Gamma_Kh\|\ge(\nu-\eta)\|h\|$ on $M_0$. For $f\in\ker\Gamma$, put $u=Tf$ and $n=f-Ru$. Then $\Tmax n=0$, so $n=Eh$ with $h=E^{-1}(f-RTf)$. The map $f\mapsto h$ is continuous from $\ker\Gamma$ (graph norm) to $K$, so $M=\{f\in\ker\Gamma:\ h\in M_0\}$ is closed for the graph norm and of finite codimension in $\ker\Gamma$. Since $\Gamma f=0$, we have $\Gamma_Kh=\Gamma n=-\Gamma Ru$. For $f\in M$,
\[
\|h\|\le\frac{\|\Gamma R\|\,\|u\|}{\nu-\eta},\qquad
\|f\|\le\|R\|\,\|u\|+\|E\|\,\|h\|\le\Bigl(\|R\|+\frac{\|E\|\,\|\Gamma R\|}{\nu-\eta}\Bigr)\|Tf\|.
\]
Lemma~\ref{lem:minor} and $\eta\to0$ give the claim.
\end{proof}

\begin{theorem}[Upper bound]\label{thm:major}
Assume \textup{(A1)--(A3)} and let $\Lambda\in\cL(Z,\Dmax)$ with $\Gamma\Lambda=I_Z$, and $Q\in\cL(X,K)$ with $QE=I_K$ and $Q\Lambda=0$. Then
\[
r_+(T)\ \le\ \|\Tmax\Lambda\|\,\|Q\|\;d_+(\Gamma_K).
\]
\end{theorem}
\begin{proof}
Let $\eta>d_+(\Gamma_K)$. By Lemma~\ref{lem:mazur}(b) there is $G\in\cL(K,Z)$ with $\|G\|<\eta$ and $K_0=\ker(\Gamma_K-G)$ infinite-dimensional. For $h\in K_0$ put $f_h=Eh-\Lambda Gh\in\Dmax$. Then $\Gamma f_h=\Gamma_Kh-Gh=0$, so $f_h\in D(T)$, and $Tf_h=-\Tmax\Lambda Gh$. Let $D=-\Tmax\Lambda\,G\,Q\in\cL(X,Y)$. Since $Qf_h=h$, $Df_h=Tf_h$, so $f_h\in\ker(T-D)$, and $h\mapsto f_h$ is injective. Thus $\ker(T-D)$ is infinite-dimensional, $T-D\notin\Phi_+$, and $\|D\|\le\|\Tmax\Lambda\|\,\|Q\|\,\eta$.
\end{proof}

Theorems~\ref{thm:qual}, \ref{thm:minor} and~\ref{thm:major} prove Theorem~\ref{thmB}.

\section{Transport and boundary-coupled systems}\label{sec:transport}

\subsection{Vector-valued transport with an operator boundary coupling}

Let $H$ be a Banach space, $1\le p<\infty$, $X=Y=L^p(0,1;H)$, $\Psi\in\cL(H)$, and
\[
A_\Psi f=f',\qquad D(A_\Psi)=\{f\in W^{1,p}(0,1;H):\ f(0)=\Psi f(1)\}.
\]
For $\lambda\in\mathbb C$ let
\[
\Delta_\lambda=I-e^{\lambda}\Psi\in\cL(H),\qquad \omega_\lambda=\max\{1,e^{\Re\lambda}\},\qquad \omega'_\lambda=\max\{1,e^{-\Re\lambda}\},
\]
so that $\omega_\lambda\omega'_\lambda=e^{|\Re\lambda|}$.

\begin{lemma}\label{lem:data}
With $\Tmax=\lambda-\frac{d}{dx}$ on $\Dmax=W^{1,p}(0,1;H)$ and $\Gamma f=f(0)-\Psi f(1)\in Z=H$, hypotheses \textup{(A1)--(A3)} hold with $K=H$ and
\[
(Ru)(x)=-\int_0^xe^{\lambda(x-s)}u(s)\,ds,\qquad Eh=e^{\lambda\,\cdot}h,\qquad \Gamma_K=\Delta_\lambda,
\]
and $\|R\|\le\omega_\lambda$, $\|E\|\le\omega_\lambda$, $\|\Gamma R\|\le\omega_\lambda\|\Psi\|$. Moreover $\Lambda z=(1-x)e^{\lambda x}z$ and $Qf=\int_0^1(6x-2)e^{-\lambda x}f(x)\,dx$ satisfy $\Gamma\Lambda=I$, $QE=I$, $Q\Lambda=0$, with $\|\Tmax\Lambda\|\le\omega_\lambda$ and $\|Q\|\le4\omega'_\lambda$.
\end{lemma}
\begin{proof}
We have $(Ru)'=-u+\lambda Ru$, so $(\lambda-\frac d{dx})Ru=u$, and $R$ is bounded into $W^{1,p}$. The kernel of $\lambda-\frac d{dx}$ on $W^{1,p}$ is $\{e^{\lambda x}h\}$, and $E$ is a bijection. $\Gamma$ is continuous on $W^{1,p}$ (traces) and surjective since $\Gamma\Lambda z=z$, and $\Gamma Eh=h-e^\lambda\Psi h$. The Volterra kernel $e^{\lambda(x-s)}\mathbf 1_{s<x}$ is bounded by $\omega_\lambda$, and Young's inequality gives $\|R\|\le\int_0^1|e^{\lambda t}|\,dt\le\omega_\lambda$; also $\|e^{\lambda\cdot}h\|_p\le\omega_\lambda\|h\|$, and $\Gamma Ru=\Psi\int_0^1e^{\lambda(1-s)}u(s)\,ds$ gives $\|\Gamma R\|\le\omega_\lambda\|\Psi\|$ by H\"older's inequality. Next, $(\lambda-\frac d{dx})[(1-x)e^{\lambda x}]=e^{\lambda x}$, so $\|\Tmax\Lambda\|\le\omega_\lambda$. Finally $QEh=\int_0^1(6x-2)\,dx\;h=h$, $Q\Lambda z=\int_0^1(6x-2)(1-x)\,dx\;z=0$, and $\|Q\|\le\|(6x-2)e^{-\lambda x}\|_{L^{p'}}\le4\omega'_\lambda$.
\end{proof}

\begin{theorem}\label{thm:transport}
For every $\lambda\in\mathbb C$:
\begin{enumerate}[label=(\roman*)]
\item $\lambda-A_\Psi\in\Phi_\pm$ if and only if $\Delta_\lambda\in\Phi_\pm$, with the same nullity, defect and index; in particular $\sigma_{\mathrm{eap}}(A_\Psi)=\{\lambda:\ I-e^\lambda\Psi\notin\Phi_+^-\}$;
\item
\[
\frac{\nu(\Delta_\lambda)}{\omega_\lambda\bigl(\nu(\Delta_\lambda)+\omega_\lambda\|\Psi\|\bigr)}\ \le\ r_+(\lambda-A_\Psi)\ \le\ 4\,e^{|\Re\lambda|}\,d_+(\Delta_\lambda).
\]
\end{enumerate}
\end{theorem}
\begin{proof}
Combine Theorems~\ref{thm:qual}, \ref{thm:minor} and~\ref{thm:major} with Lemma~\ref{lem:data}.
\end{proof}

\begin{corollary}\label{cor:pseudo}
For every $\varepsilon>0$,
\[
\Sigma_+\cup\bigl\{\lambda:\ 4e^{|\Re\lambda|}d_+(\Delta_\lambda)<\varepsilon\bigr\}
\ \subseteq\ \sigma_{\mathrm{eap},\varepsilon}(A_\Psi)\ \subseteq\
\Sigma_+\cup\Bigl\{\lambda:\ \frac{\nu(\Delta_\lambda)}{\omega_\lambda(\nu(\Delta_\lambda)+\omega_\lambda\|\Psi\|)}<\varepsilon\Bigr\},
\]
where $\Sigma_+=\{\lambda:\ I-e^\lambda\Psi\ \text{is Fredholm of index}>0\}$.
\end{corollary}
\begin{proof}
Lemma~\ref{lem:sublevel} and Theorem~\ref{thm:transport}.
\end{proof}

When $H$ is a Hilbert space, $\nu=d_+=\mE$ in Theorem~\ref{thm:transport}(ii). The constants there are exponential in $|\Re\lambda|$; Section~\ref{sec:sharp} shows that, for $p=2$, a better choice of the data removes this loss.

\subsection{Boundary-coupled \texorpdfstring{$2\times2$}{2x2} systems and the Schur complement}\label{sec:schur}

Let $\alpha,\beta\in\cL(H)$ and consider
\[
\calA=\begin{pmatrix}\frac d{dx}&0\\0&\frac d{dx}\end{pmatrix},\qquad
D(\calA)=\{(f,g)\in W^{1,p}(0,1;H)^2:\ f(0)=\alpha g(1),\ g(0)=\beta f(1)\}
\]
in $L^p(0,1;H)^2=L^p(0,1;\widetilde H)$, $\widetilde H=H\oplus_pH$. Both diagonal entries equal $\frac d{dx}$, the off-diagonal entries vanish, and the whole coupling sits in the domain. This is the transport operator of Section~\ref{sec:transport} on $\widetilde H$ with
\[
\widetilde\Psi=\begin{pmatrix}0&\alpha\\\beta&0\end{pmatrix},\qquad
M(\lambda)=I-e^\lambda\widetilde\Psi=\begin{pmatrix}I&-e^\lambda\alpha\\-e^\lambda\beta&I\end{pmatrix}.
\]
Let $S_\lambda=I-e^{2\lambda}\beta\alpha$ be the Schur complement, $\kappa=\|e^\lambda\alpha\|$ and $\ell=1+\|e^\lambda\beta\|$.

\begin{lemma}\label{lem:schur}
$M(\lambda)=LU$ with
\[
L=\begin{pmatrix}I&0\\-e^\lambda\beta&I\end{pmatrix},\qquad
U=\begin{pmatrix}I&-e^\lambda\alpha\\0&S_\lambda\end{pmatrix},
\]
$L$ invertible and $\|L\|,\|L^{-1}\|\le\ell$. Consequently:
\begin{enumerate}[label=(\alph*)]
\item $M(\lambda)\in\Phi_\pm$ if and only if $S_\lambda\in\Phi_\pm$, with the same nullity, defect and index;
\item $d_+(M(\lambda))\le d_+(S_\lambda)$;
\item $\nu(M(\lambda))\ge\nu(S_\lambda)/\bigl(\ell\,(\nu(S_\lambda)+1+\kappa)\bigr)$.
\end{enumerate}
\end{lemma}
\begin{proof}
The factorization is checked directly, and $L^{-1}$ is obtained by changing the sign of the $(2,1)$ entry. (a) $\ker U=\{(e^\lambda\alpha y,y):\ y\in\ker S_\lambda\}$ and $\Ran U=H\oplus\Ran S_\lambda$; compose with the invertible $L$. (b) If $S_\lambda-G\notin\Phi_+$, then $U-\operatorname{diag}(0,G)\notin\Phi_+$ by (a), and, since $L\operatorname{diag}(0,G)=\operatorname{diag}(0,G)$, $M(\lambda)-\operatorname{diag}(0,G)=L\,(U-\operatorname{diag}(0,G))\notin\Phi_+$, with $\|\operatorname{diag}(0,G)\|=\|G\|$. (c) Let $M_0\subset H$ have finite codimension with $\|S_\lambda y\|\ge(\nu(S_\lambda)-\eta)\|y\|$ on $M_0$. For $(x,y)\in H\times M_0$, $\|y\|\le\|U(x,y)\|/(\nu-\eta)$ and $\|x\|\le\|x-e^\lambda\alpha y\|+\kappa\|y\|$, so $\|(x,y)\|\le(1+(1+\kappa)/(\nu-\eta))\|U(x,y)\|$. Hence $\nu(U)\ge\nu(S_\lambda)/(\nu(S_\lambda)+1+\kappa)$, and $\nu(LU)\ge\nu(U)/\|L^{-1}\|$.
\end{proof}

\begin{theorem}\label{thm:systeme}
For every $\lambda\in\mathbb C$:
\begin{enumerate}[label=(\roman*)]
\item $\lambda-\calA\in\Phi_\pm$ if and only if $S_\lambda=I-e^{2\lambda}\beta\alpha\in\Phi_\pm$, with the same nullity, defect and index;
\item with $\nu_*=\nu(S_\lambda)/\bigl(\ell(\nu(S_\lambda)+1+\kappa)\bigr)$ and $\psi=\max\{\|\alpha\|,\|\beta\|\}$,
\[
\frac{\nu_*}{\omega_\lambda(\nu_*+\omega_\lambda\psi)}\ \le\ r_+(\lambda-\calA)\ \le\ 4\,e^{|\Re\lambda|}\,d_+(S_\lambda).
\]
\end{enumerate}
\end{theorem}
\begin{proof}
Apply Theorem~\ref{thm:transport} on $\widetilde H$, where $\|\widetilde\Psi\|=\psi$, and then Lemma~\ref{lem:schur}; the function $x\mapsto x/(\omega_\lambda(x+\omega_\lambda\psi))$ is increasing.
\end{proof}

\begin{example}[Identity coupling]\label{ex:id}
Let $H=\ell^2(\mathbb N)$, $p=2$, $\alpha=\beta=I$. Then $S_\lambda=(1-e^{2\lambda})I$ and $\sigma_{\mathrm{eap}}(\calA)=i\pi\mathbb Z$.
\end{example}

\begin{example}[Shift coupling]\label{ex:shift}
Let $H=\ell^2(\mathbb N)$, $p=2$, $\alpha=V$ the unilateral shift and $\beta=I$. Then $S_\lambda=I-zV$ with $z=e^{2\lambda}$, $\mE(S_\lambda)=|1-e^{2\Re\lambda}|$ and $\sigma_{\mathrm{eap}}(\calA)=\{\lambda:\ \Re\lambda=0\}$; moreover $\lambda-\calA$ is invertible for $\Re\lambda<0$ and Fredholm of index $-1$ for $\Re\lambda>0$.
\end{example}
\begin{proof}
The image $u=\pi(V)$ of $V$ in the Calkin algebra is unitary with spectrum $\mathbb T$, since $V^*V=I$, $I-VV^*$ has rank one and $\sess(V)=\mathbb T$. In $C^*(u)\cong C(\mathbb T)$, $\pi(S_\lambda^*S_\lambda)$ is the function $w\mapsto|1-zw|^2$, whose minimum on $\mathbb T$ is $(1-|z|)^2$; thus $\mE(S_\lambda)=|1-|z||$. If $|z|<1$, $S_\lambda$ is invertible; if $|z|>1$, $S_\lambda=-z(V-z^{-1})$ is Fredholm of index $-1$, since for $|\mu|<1$ the operator $V-\mu$ is bounded below by $1-|\mu|$ and $\ker(V^*-\bar\mu)$ is spanned by $\sum_n\bar\mu^ne_n$; if $|z|=1$, $\mE(S_\lambda)=0$, so $S_\lambda\notin\Phi_+$ by Lemma~\ref{lem:hilbert}. Conclude by Theorem~\ref{thm:systeme}(i).
\end{proof}

In Example~\ref{ex:id}, $\sigma_{\mathrm{eap}}(\calA)$ is discrete, in Example~\ref{ex:shift} it is a line; Corollary~\ref{cor:exacts} below computes the radii exactly.

\section{Quantitative stability and optimal compensation}\label{sec:triangular}

\subsection{Bounded upper-triangular matrices: optimal compensation}

In the reduction of Section~\ref{sec:reduction}, the boundary map compensates the infinite-dimensional kernel of $\Tmax$ through the operator $\Gamma_K$. For bounded upper-triangular matrices, a coupling may similarly compensate the cokernel of one diagonal entry against directions in which the other fails to be bounded below. Let $\mathcal H_1,\mathcal H_2$ be separable Hilbert spaces, $A\in\cL(\mathcal H_1)$, $B\in\cL(\mathcal H_2)$, $C\in\cL(\mathcal H_2,\mathcal H_1)$ and
\[
\mathcal M_C=\begin{pmatrix}A&C\\0&B\end{pmatrix}\in\cL(\mathcal H_1\oplus\mathcal H_2).
\]
We determine the largest semi-Fredholm radius that a coupling of given norm can produce. Recall that $r_+=\mE$ for bounded operators on Hilbert spaces (Lemma~\ref{lem:hilbert}) and that $\mE(T)=0$ if and only if $T\notin\Phi_+$.

\begin{lemma}\label{lem:weaknull}
Let $T$ be a bounded operator between Hilbert spaces and $(z_n)$ an orthonormal sequence. Then $\mE(T)\le\liminf_n\|Tz_n\|$.
\end{lemma}
\begin{proof}
Suppose $\liminf_n\|Tz_n\|<s<\mE(T)$. The spectral projection $P=\mathsf E_{|T|}([0,s))$ has finite rank, so $Pz_n\to0$, and $\|Tz\|^2=\||T|Pz\|^2+\||T|(I-P)z\|^2\ge s^2\|(I-P)z\|^2$ gives $\liminf_n\|Tz_n\|\ge s$, a contradiction.
\end{proof}

\begin{theorem}[Optimal compensation]\label{thm:compensation}
Assume $\dim\mathcal H_2=\infty$, let $t\ge0$ and
\[
\rho_t(A,B)=\sup\{r_+(\mathcal M_C):\ \|C\|\le t\}.
\]
The supremum is attained, and:
\begin{enumerate}[label=(\roman*)]
\item if $\dim R(A)^\perp=\infty$, then $\rho_t(A,B)=\min\bigl\{\mE(A),\ (t^2+\mE(B)^2)^{1/2}\bigr\}$, attained at $C=tJ$ for any isometry $J$ of $\mathcal H_2$ into $R(A)^\perp$;
\item if $\dim R(A)^\perp<\infty$, then $\rho_t(A,B)=\min\{\mE(A),\mE(B)\}$ for every $t$, attained at $C=0$.
\end{enumerate}
\end{theorem}
\begin{proof}
\emph{Step 1: $r_+(\mathcal M_C)\le\mE(A)$ for every $C$.} We may assume $\mE(A)<\infty$. For $\eta>0$, the projection $P=\mathsf E_{|A|}([0,\mE(A)+\eta])$ has infinite rank. With $G=AP$ we have $\|G\|\le\mE(A)+\eta$ and $(A-G)P=0$, so $\mathcal M_C-\operatorname{diag}(G,0)$ vanishes on $\Ran P\oplus\{0\}$ and is not in $\Phi_+$.

\emph{Step 2: $r_+(\mathcal M_C)\le(t^2+\mE(B)^2)^{1/2}$ if $\|C\|\le t$.} Since $\dim\mathcal H_2=\infty$, $\mE(B)<\infty$, and the projections $\mathsf E_{|B|}([\mE(B)-\frac1n,\mE(B)+\frac1n])$ have infinite rank; choose inductively an orthonormal sequence $(y_n)$ with $y_n$ in the $n$-th range, so that $\|By_n\|=\||B|y_n\|\to\mE(B)$. The vectors $z_n=(0,y_n)$ are orthonormal and $\|\mathcal M_Cz_n\|^2=\|Cy_n\|^2+\|By_n\|^2\le t^2+\|By_n\|^2$. Lemma~\ref{lem:weaknull} and Lemma~\ref{lem:hilbert} give the claim.

\emph{Step 3: if $\dim R(A)^\perp<\infty$, then $r_+(\mathcal M_C)\le\mE(B)$ for every $C$.} If $A\notin\Phi_+$, Step~1 gives $r_+(\mathcal M_C)=0$. Let $A\in\Phi_+$; then $R(A)$ is closed and the Moore--Penrose inverse $A^\dagger$ is bounded, with $AA^\dagger$ the orthogonal projection onto $R(A)$. For $\eta>0$, let $Q=\mathsf E_{|B|}([0,\mE(B)+\eta])$ and $G=BQ$; then $\|G\|\le\mE(B)+\eta$ and $\Ran Q\subset\ker(B-G)$. Let $\Pi$ be the orthogonal projection onto $R(A)^\perp$, of finite rank. The subspace $W_0=\Ran Q\cap\ker(\Pi C)$ has finite codimension in $\Ran Q$, hence infinite dimension. For $y\in W_0$, $Cy\in R(A)$, and $x=-A^\dagger Cy$ satisfies $Ax+Cy=0$. Thus $y\mapsto(-A^\dagger Cy,y)$ maps $W_0$ injectively into $\ker(\mathcal M_C-\operatorname{diag}(0,G))$, which is therefore infinite-dimensional.

\emph{Step 4: attainment.} In case (i), $R(A)^\perp$ is an infinite-dimensional subspace of a separable space, so an isometry $J\colon\mathcal H_2\to R(A)^\perp$ exists. For $C=tJ$ we have $A^*J=0$, since $R(A)^\perp=\ker A^*$, and $J^*J=I$; hence
\[
\mathcal M_C^*\mathcal M_C=A^*A\oplus(t^2I+B^*B),\qquad |\mathcal M_C|=|A|\oplus(t^2I+|B|^2)^{1/2}.
\]
The same factorization of $\mathcal M_C^*\mathcal M_C$ under the condition $R(C)\subset R(A)^\perp$ is used by Lee \cite[Cor.~5]{Lee00} for the reduced minimum modulus. Since $\mE(\mathcal M_C)=\mE(|\mathcal M_C|)$ and $|\mathcal M_C|=|A|\oplus f(|B|)$ with the increasing function $f(s)=(t^2+s^2)^{1/2}$, Lemma~\ref{lem:hilbert} applied to $|\mathcal M_C|$ and Lemma~\ref{lem:normal} give $r_+(\mathcal M_C)=\min\{\mE(A),(t^2+\mE(B)^2)^{1/2}\}$. In case (ii), $\mathcal M_0=A\oplus B$ and $r_+(\mathcal M_0)=\min\{\mE(A),\mE(B)\}$ by Lemma~\ref{lem:hilbert}. Steps 1--3 show that these values are upper bounds for every admissible $C$.
\end{proof}

Thus, if $\dim R(A)^\perp=\infty$, a coupling of norm $t\ge\mE(A)$ can achieve $r_+(\mathcal M_C)=r_+(A)$ whatever $B$ is, and, for $0\le r\le\mE(A)$, the least coupling norm for which one can achieve $r_+(\mathcal M_C)\ge r$ is $(r^2-\mE(B)^2)_+^{1/2}$. If $\dim R(A)^\perp<\infty$, no coupling improves on the decoupled matrix.

\begin{example}\label{ex:halmos}
Let $\mathcal H_0$ be an infinite-dimensional separable Hilbert space, $\mathcal H_1=\mathcal H_2=\ell^2(\mathbb N;\mathcal H_0)$, $A=V$ the unilateral shift, $B=V^*$, and $C_t=tE_0$, where $E_0$ is the orthogonal projection onto the first coordinate. Here $\mE(A)=1$, $\mE(B)=0$ and $\dim R(A)^\perp=\infty$, so $\rho_t(A,B)=\min\{1,t\}$. This value is attained at $C_t$: since $V^*E_0=0$ and $VV^*=I-E_0$, $\mathcal M_{C_t}^*\mathcal M_{C_t}=I\oplus\bigl(t^2E_0+(I-E_0)\bigr)$, whence $r_+(\mathcal M_{C_t})=\min\{1,t\}$. Since $C_t$ is not of the form $tJ$, the maximizer in Theorem~\ref{thm:compensation} is not unique. For $t=0$, $\mathcal M_0=V\oplus V^*\notin\Phi_+$; for $t=1$, $\mathcal M_{C_1}$ is unitarily equivalent to the bilateral shift on $\ell^2(\mathbb Z;\mathcal H_0)$.
\end{example}

\begin{corollary}[Essential pseudospectra of all completions]\label{cor:completions}
Assume $\dim\mathcal H_2=\infty$. For $\varepsilon>0$ and $t\in[0,\infty]$, with $\sigma_{\mathrm e+}(T)=\{\lambda:\ \lambda-T\notin\Phi_+\}$ and $\sigma_{\mathrm e+,\varepsilon}(T)=\{\lambda:\ r_+(\lambda-T)<\varepsilon\}$,
\begin{multline*}
\bigcap_{\|C\|\le t}\sigma_{\mathrm e+,\varepsilon}(\mathcal M_C)=\{\lambda:\ \mE(\lambda-A)<\varepsilon\}\\
\cup\{\lambda:\ \dim R(\lambda-A)^\perp=\infty,\ t^2+\mE(\lambda-B)^2<\varepsilon^2\}
\cup\{\lambda:\ \dim R(\lambda-A)^\perp<\infty,\ \mE(\lambda-B)<\varepsilon\}.
\end{multline*}
The middle set is empty when $t\ge\varepsilon$. In particular
\[
\bigcap_{C}\sigma_{\mathrm e+}(\mathcal M_C)=\sigma_{\mathrm e+}(A)\cup\{\lambda\in\sigma_{\mathrm e+}(B):\ \dim R(\lambda-A)^\perp<\infty\}.
\]
\end{corollary}
\begin{proof}
Since $\lambda-\mathcal M_C=\begin{psmallmatrix}\lambda-A&-C\\0&\lambda-B\end{psmallmatrix}$ and the ball $\|C\|\le t$ is symmetric, $\lambda$ belongs to every $\sigma_{\mathrm e+,\varepsilon}(\mathcal M_C)$ with $\|C\|\le t$ if and only if $\rho_t(\lambda-A,\lambda-B)<\varepsilon$, because the supremum is attained. For $t=\infty$, Theorem~\ref{thm:compensation} gives directly
\[
\rho_\infty(\lambda-A,\lambda-B)=
\begin{cases}
\mE(\lambda-A),& \dim R(\lambda-A)^\perp=\infty,\\
\min\{\mE(\lambda-A),\mE(\lambda-B)\},& \dim R(\lambda-A)^\perp<\infty.
\end{cases}
\]
The supremum is again attained: at $C=\mE(\lambda-A)J$, with $J$ an isometry of $\mathcal H_2$ into $R(\lambda-A)^\perp$, in the first case, and at $C=0$ in the second. This gives the first formula also for $t=\infty$. For the last one, $\lambda\in\sigma_{\mathrm e+}(\mathcal M_C)$ for every $C$ if and only if $\rho_\infty(\lambda-A,\lambda-B)=0$, and $\mE(T)=0$ if and only if $T\notin\Phi_+$.
\end{proof}

\begin{remark}\label{rem:completion-lit}
The last identity is the qualitative completion result: $\mathcal M_C\in\Phi_+$ for some $C$ if and only if $A\in\Phi_+$ and either $B\in\Phi_+$ or $\dim R(A)^\perp=\infty$. For Hilbert spaces, necessary and sufficient conditions of this kind are given by Cao, Guo and Meng \cite{CGM06}; see also \cite{ZW12} for the left spectrum. In Banach spaces, Djordjevi\'c \cite[Thm.~4.6]{Djo02} proves, for left Fredholm operators, that $\mathcal M_C\in\Phi_l$ for some $C$ if $A\in\Phi_l$ and either $B\in\Phi_l$, or $R(B)$ and $N(B)$ are closed and complemented and $N(B)$ embeds into $X/R(A)$; conversely, read on Hilbert spaces, if $\mathcal M_C\in\Phi_l$ for some $C$, then $A\in\Phi_l$ and either $B\in\Phi_l$, or $R(B)$ is not closed, or $\dim R(A)^\perp\ge\dim N(B)$. On Hilbert spaces $\Phi_l=\Phi_+$, and the two conditions differ only when $R(B)$ is not closed; \cite[Cor.~4.7]{Djo02} accordingly gives two inclusions for $\bigcap_C\sigma_{\mathrm{le}}(\mathcal M_C)$. For separable spaces this gap is closed by Steps~3 and~4: if $\dim R(A)^\perp=\infty$, the coupling $C=tJ$ with $t>0$ gives $\mathcal M_C\in\Phi_+$ whatever $B$ is, and if $\dim R(A)^\perp<\infty$, no coupling gives $\mathcal M_C\in\Phi_+$ unless $B\in\Phi_+$. The lower semi-Fredholm version follows by passing to adjoints: $\mathcal M_C^*$ is unitarily equivalent to $\begin{psmallmatrix}B^*&C^*\\0&A^*\end{psmallmatrix}$, and the role of $R(A)^\perp$ is played by $\ker B$, provided $\dim\mathcal H_1=\infty$.

The reduced minimum modulus of $\mathcal M_C$ was studied by Lee \cite{Lee00}, who proves, when $B$ or $A^*$ is injective,
\[
\frac{\gamma(A)\gamma(B)}{\max\{\gamma(A),\gamma(B)\}+\|C\|}\le\gamma(\mathcal M_C),
\]
and the boundedness below of $\mathcal M_C$ by Hwang and Lee \cite{HL01}. On Hilbert spaces $\gamma(T)=\inf\bigl(\sigma(|T|)\setminus\{0\}\bigr)$ for $T\ne0$, so that $\gamma(T)\le\mE(T)$ for $T\in\Phi_+$; but $\gamma$ is not invariant under compact perturbations and detects the closedness of the range, not the distance to the complement of $\Phi_+$. Results on $\gamma(\mathcal M_C)$ therefore neither imply nor follow from Theorem~\ref{thm:compensation}, which concerns $r_+(\mathcal M_C)=\mE(\mathcal M_C)$ under the constraint $\|C\|\le t$.
\end{remark}

\subsection{Two-sided bounds and exact values}\label{sec:sharp}

In this subsection $p=2$ and $a=\Re\lambda$. Let
\[
\theta(a)=\frac{1-e^{-|a|}}{|a|},\qquad \varrho(a)=\frac{\sinh|a|}{|a|},\qquad \varphi(a)=\frac{2a}{e^{a}-1},
\]
extended by continuity with $\theta(0)=\varrho(0)=1$ and $\varphi(0)=2$. As $|a|\to\infty$, $\theta(a)\sim1/|a|$ and $\varrho(a)\sim e^{|a|}/(2|a|)$, while $\varphi(a)\sim2ae^{-a}$ as $a\to+\infty$ and $\varphi(a)\sim2|a|$ as $a\to-\infty$.

\subsubsection{Two-sided bounds}
Theorems~\ref{thm:minor} and~\ref{thm:major} hold for every right inverse $R$ and every admissible pair $(\Lambda,Q)$; we now choose them according to the sign of $a$.

\begin{lemma}\label{lem:data2}
Let $H$ be a Banach space and $p=2$.
\begin{enumerate}[label=(\alph*)]
\item If $a\ge0$, $(\widetilde Ru)(x)=\int_x^1e^{\lambda(x-s)}u(s)\,ds$ is a bounded right inverse of $\Tmax$ with $\|\widetilde R\|\le\theta(a)$ and $\|E\|\,\|\Gamma\widetilde R\|\le\varrho(a)$.
\item If $a\le0$, the operator $R$ of Lemma~\ref{lem:data} satisfies $\|R\|\le\theta(a)$ and $\|E\|\,\|\Gamma R\|\le\|\Psi\|\,e^{-|a|}\varrho(a)$.
\item For every $a$ there are $\Lambda\in\cL(H,\Dmax)$ and $Q\in\cL(X,H)$ with $\Gamma\Lambda=I$, $QE=I$, $Q\Lambda=0$ and $\|\Tmax\Lambda\|\,\|Q\|=\varphi(a)$.
\end{enumerate}
\end{lemma}
\begin{proof}
We use $|e^{\lambda t}|=e^{at}$, Young's inequality for convolution kernels, and $\|\int_0^1k(s)u(s)\,ds\|\le\|k\|_{L^2}\|u\|_{L^2}$ for $H$-valued $u$.

(a) $(\widetilde Ru)'=\lambda\widetilde Ru-u$, so $(\lambda-\frac d{dx})\widetilde Ru=u$, and $\widetilde R$ is bounded into $W^{1,2}$. The kernel $e^{\lambda(x-s)}\mathbf 1_{s>x}$ has $L^1$ norm in $x-s$ equal to $\int_0^1e^{-at}\,dt=\theta(a)$. Since $(\widetilde Ru)(1)=0$, $\Gamma\widetilde Ru=\int_0^1e^{-\lambda s}u(s)\,ds$, so $\|\Gamma\widetilde R\|\le\|e^{-a\cdot}\|_{L^2}$. Finally $\|E\|=\|e^{a\cdot}\|_{L^2}$ and
\[
\|e^{a\cdot}\|_{L^2}\|e^{-a\cdot}\|_{L^2}=\Bigl(\frac{e^{2a}-1}{2a}\cdot\frac{1-e^{-2a}}{2a}\Bigr)^{1/2}=\frac{e^a-e^{-a}}{2a}=\varrho(a).
\]
(b) The kernel of $R$ has $L^1$ norm $\int_0^1e^{at}\,dt=\theta(a)$. Since $\Gamma Ru=\Psi\int_0^1e^{\lambda(1-s)}u(s)\,ds$, $\|E\|\,\|\Gamma R\|\le\|\Psi\|\,\|e^{a\cdot}\|_{L^2}^2=\|\Psi\|(1-e^{-2|a|})/(2|a|)=\|\Psi\|e^{-|a|}\varrho(a)$.

(c) Let $g$ vanish on $[\frac12,1]$ and equal $\overline{e^{-\lambda s}}/\|e^{-\lambda\cdot}\|^2_{L^2(0,1/2)}$ on $[0,\frac12]$, and let $\xi(x)=e^{\lambda x}\bigl(1-\int_0^xe^{-\lambda s}g(s)\,ds\bigr)$. Then $\xi\in W^{1,2}$, $\xi(0)=1$, $\xi=0$ on $[\frac12,1]$, and $\lambda\xi-\xi'=g$. Put $\Lambda z=\xi z$; then $\Gamma\Lambda z=\xi(0)z-\Psi\xi(1)z=z$ and $\|\Tmax\Lambda\|=\|g\|_{L^2}=\|e^{-\lambda\cdot}\|_{L^2(0,1/2)}^{-1}$. Let $q$ vanish on $[0,\frac12]$ and equal $\overline{e^{\lambda x}}/\|e^{\lambda\cdot}\|^2_{L^2(1/2,1)}$ on $[\frac12,1]$, and $Qf=\int_0^1q(x)f(x)\,dx$. Then $QEh=h$, $Q\Lambda=0$ (disjoint supports) and $\|Q\|=\|e^{\lambda\cdot}\|_{L^2(1/2,1)}^{-1}$. Finally
\[
\|e^{-a\cdot}\|^2_{L^2(0,1/2)}\,\|e^{a\cdot}\|^2_{L^2(1/2,1)}=\frac{1-e^{-a}}{2a}\cdot\frac{e^{2a}-e^{a}}{2a}=\frac{(e^a-1)^2}{4a^2}.\qedhere
\]
\end{proof}

\begin{theorem}\label{thm:optim}
Let $H$ be a Banach space, $p=2$, and $\gamma(a)=\varrho(a)$ for $a\ge0$, $\gamma(a)=\|\Psi\|e^{-|a|}\varrho(a)$ for $a<0$. Then
\[
\frac{\nu(\Delta_\lambda)}{\theta(a)\,\nu(\Delta_\lambda)+\gamma(a)}\ \le\ r_+(\lambda-A_\Psi)\ \le\ \varphi(a)\,d_+(\Delta_\lambda).
\]
If $H$ is an infinite-dimensional Hilbert space and $m=\mE(\Delta_\lambda)>0$, the ratio of the upper to the lower bound equals $1+e^{-a}+2e^{-a}m$ for $a\ge0$ and $2m+\|\Psi\|(1+e^{a})$ for $a<0$; it never exceeds $4(1+\|\Psi\|)$. In particular, for all $\lambda$,
\[
\frac{\varphi(\Re\lambda)}{4(1+\|\Psi\|)}\,\mE(I-e^\lambda\Psi)\ \le\ r_+(\lambda-A_\Psi)\ \le\ \varphi(\Re\lambda)\,\mE(I-e^\lambda\Psi).
\]
\end{theorem}
\begin{proof}
The bounds follow from Theorems~\ref{thm:minor} and~\ref{thm:major} and Lemma~\ref{lem:data2}. In the Hilbert case $\nu=d_+=m$. For $a\ge0$, $\varphi\theta=2e^{-a}$ and $\varphi\varrho=(e^a-e^{-a})/(e^a-1)=1+e^{-a}$, so the ratio is $\varphi(\theta m+\varrho)=1+e^{-a}+2e^{-a}m$, and $m\le\|\Delta_\lambda\|\le1+e^a\|\Psi\|$ bounds it by $4+2\|\Psi\|$. For $a<0$, put $c=-a$; then $\varphi=2/\theta$ and $\varphi e^{-c}\varrho=(1-e^{-2c})/(1-e^{-c})=1+e^{-c}$, so the ratio is $2m+\|\Psi\|(1+e^{-c})\le2+4\|\Psi\|$.
\end{proof}

Thus, up to the factor $4(1+\|\Psi\|)$, which does not depend on $\lambda$, the semi-Fredholm radius equals $\varphi(\Re\lambda)\,\mE(I-e^\lambda\Psi)$. The weight $\varphi$ decays exponentially as $\Re\lambda\to+\infty$ and grows linearly as $\Re\lambda\to-\infty$; as $\Re\lambda\to+\infty$ it compensates the growth of $\mE(\Delta_\lambda)$, which is then of order $e^{\Re\lambda}$ when $\Psi$ is bounded below modulo compact operators.

\begin{corollary}[Robustness with respect to the domain coupling]\label{cor:coupling-robust}
Let $p=2$ and $\Psi,\Psi'\in\cL(H)$, where $H$ is a Hilbert space of infinite dimension. For $\lambda=a+ib$ set
$m_\Psi(\lambda)=\mE(I-e^\lambda\Psi)$. Then
\[
\mE(I-e^\lambda\Psi')\ge
\bigl(m_\Psi(\lambda)-e^a\|\Psi'-\Psi\|\bigr)_+.
\]
Consequently
\[
r_+(\lambda-A_{\Psi'})\ge
\frac{\varphi(a)}{4(1+\|\Psi'\|)}
\bigl(m_\Psi(\lambda)-e^a\|\Psi'-\Psi\|\bigr)_+ .
\]
In particular, if $m_\Psi(\lambda)>0$, every coupling $\Psi'$ satisfying
\[
\|\Psi'-\Psi\|<e^{-a}m_\Psi(\lambda)
\]
has $\lambda-A_{\Psi'}\in\Phi_+$.
\end{corollary}
\begin{proof}
By Proposition~\ref{prop:lipschitz-radius}, applied to the bounded operators
$I-e^\lambda\Psi$ and $I-e^\lambda\Psi'$, and Lemma~\ref{lem:hilbert},
\[
\bigl|\mE(I-e^\lambda\Psi')-\mE(I-e^\lambda\Psi)\bigr|
\le e^a\|\Psi'-\Psi\|.
\]
The first inequality follows. Apply the lower estimate in Theorem~\ref{thm:optim} with $\Psi'$ in place of $\Psi$ to obtain the second. If the right-hand side is positive, then $r_+(\lambda-A_{\Psi'})>0$, hence $\lambda-A_{\Psi'}\in\Phi_+$.
\end{proof}

\begin{remark}
Corollary~\ref{cor:coupling-robust} concerns perturbations that act only through the domain: the differential expression is unchanged, and $e^{-\Re\lambda}\mE(I-e^\lambda\Psi)$ bounds the admissible change of the boundary operator.
\end{remark}

\subsubsection{Exact values}
For $a\in\mathbb R$ and $t\in[0,\pi]$ let $G_a(t)=\sqrt{a^2+t^2}$ and $h_a(t)=|1-e^{a+it}|=\sqrt{1-2e^a\cos t+e^{2a}}$. Both are strictly increasing, and $h_a$ maps $[0,\pi]$ onto $[\,|1-e^a|,1+e^a]$. Set
\begin{equation}\label{eq:Fa}
F_a=G_a\circ h_a^{-1},\qquad F_a(m)=\sqrt{a^2+\arccos^2\Bigl(\frac{1+e^{2a}-m^2}{2e^a}\Bigr)},\qquad F_a(+\infty)=+\infty .
\end{equation}
Thus $F_a\colon[\,|1-e^a|,1+e^a]\cup\{+\infty\}\to[\,|a|,+\infty]$ is increasing and $F_a(|1-e^a|)=|a|$.

\begin{proposition}[Unitary coupling]\label{prop:unitaire}
Let $U$ be unitary on an infinite-dimensional Hilbert space $H$ and $\lambda=a+ib$. Then
\[
r_+(\lambda-A_U)=\dist\bigl(\lambda,\{\mu\in i\mathbb R:\ e^{-\mu}\in\sess(U)\}\bigr)=F_a\bigl(\mE(I-e^\lambda U)\bigr).
\]
\end{proposition}
\begin{proof}
Let $\Theta=\arg U$, defined by the Borel functional calculus with $\arg\in[0,2\pi)$. Then $\Theta$ is bounded self-adjoint, $\sigma(\Theta)\subset[0,2\pi]$, $U=e^{i\Theta}$, and $\sess(U)=e^{i\sess(\Theta)}$ by Lemma~\ref{lem:normal}. The operator $(Wf)(x)=e^{ix\Theta}f(x)$ is unitary on $L^2(0,1;H)$ and preserves $W^{1,2}$; $g=Wf$ satisfies $g(0)=f(0)$ and $g(1)=Uf(1)$, so the condition $f(0)=Uf(1)$ becomes $g(0)=g(1)$. Since $f'=e^{-ix\Theta}(g'-i\Theta g)$, $W(\lambda-A_U)W^{-1}=\lambda-\frac d{dx}+i\Theta$ on the periodic domain. In the basis $e_k(x)=e^{2i\pi kx}$ this operator, which we denote by $T_{\mathrm{per}}$, is the orthogonal sum of the bounded normal operators $N_k=\lambda-2i\pi k+i\Theta$ on $H$. Since $|N_k|\ge2\pi|k|-|\lambda|-2\pi$, for every $C>0$ we have $\mathsf E_{|T_{\mathrm{per}}|}([0,C])=\bigoplus_{k\in F_C}\mathsf E_{|N_k|}([0,C])$ with $F_C$ finite, hence $\sess(|T_{\mathrm{per}}|)\cap[0,C]=\bigcup_{k\in F_C}\sess(|N_k|)\cap[0,C]$. With Lemmas~\ref{lem:hilbert} and~\ref{lem:normal},
\[
r_+(\lambda-A_U)=\inf_k\dist(0,\sess(N_k))=\inf\{|\lambda-2i\pi k+i\phi|:\ k\in\mathbb Z,\ \phi\in\sess(\Theta)\}.
\]
The numbers $\mu=2i\pi k-i\phi$ are exactly the $\mu\in i\mathbb R$ with $e^{-\mu}\in\sess(U)$, which gives the first equality. For $w=e^{i\phi}\in\sess(U)$ put $t_w=\dist(b+\phi,2\pi\mathbb Z)\in[0,\pi]$. Then $\min_k|\lambda-2i\pi k+i\phi|=G_a(t_w)$ and $|1-e^\lambda w|=h_a(t_w)$. The set $\{t_w\}$ is compact; let $t_*$ be its minimum. By monotonicity $r_+(\lambda-A_U)=G_a(t_*)$, while $\mE(I-e^\lambda U)=\inf_w|1-e^\lambda w|=h_a(t_*)$ by Lemma~\ref{lem:normal}.
\end{proof}

\begin{proposition}[Shift coupling]\label{prop:shift}
Let $\mathcal K$ be a nonzero Hilbert space and $\Psi=V\otimes I_{\mathcal K}$ the unilateral shift $V$ tensored with the identity, acting on $\ell^2(\mathbb N;\mathcal K)$. Then $r_+(\lambda-A_\Psi)=|\Re\lambda|$ and $\mE(I-e^\lambda\Psi)=|1-e^{\Re\lambda}|$.
\end{proposition}
\begin{proof}
\emph{Reduction to the half-line.} Write $f=(f_j)_{j\ge0}$ with $f_j\in L^2(0,1;\mathcal K)$. The condition $f(0)=\Psi f(1)$ reads $f_0(0)=0$ and $f_{j+1}(0)=f_j(1)$. The map $(Jf)(x)=f_j(x-j)$ for $x\in[j,j+1)$ is unitary from $L^2(0,1;\ell^2(\mathbb N;\mathcal K))$ onto $L^2(0,\infty;\mathcal K)$, maps $D(A_\Psi)$ onto $\{F\in W^{1,2}(0,\infty;\mathcal K):\ F(0)=0\}$, and conjugates $A_\Psi$ to $\frac d{dx}$. Let $t=\lambda-\frac d{dx}$ on this domain.

\emph{Lower bound.} Multiplication by $e^{ibx}$ preserves the domain and conjugates $t$ to $a-\frac d{dx}$. For $F$ in the domain, $2\Re\langle F,F'\rangle=\lim_{x\to\infty}\|F(x)\|^2-\|F(0)\|^2=0$, so $\|aF-F'\|^2=a^2\|F\|^2+\|F'\|^2\ge a^2\|F\|^2$, and $r_+(t)\ge|a|$ by Lemma~\ref{lem:minor}.

\emph{Upper bound.} Let $\chi\in C_c^\infty(1,2)$ have norm one, $k_0\in\mathcal K$ be a unit vector, and $G_n(x)=e^{ibx}2^{-n}\chi(4^{-n}x)k_0$. The $G_n$ are orthonormal with disjoint supports, and the vectors $tG_n=e^{ibx}(aG_n^0-(G_n^0)')$, where $G_n^0=e^{-ibx}G_n$, are pairwise orthogonal with $\|tG_n\|\le|a|+4^{-n}\|\chi'\|$. The operator $D=\sum_{n\ge n_0}\langle\cdot,G_n\rangle\,tG_n$ has norm at most $|a|+4^{-n_0}\|\chi'\|$ and $(t-D)G_n=0$ for $n\ge n_0$. Hence $r_+(t)\le|a|$.

\emph{Characteristic operator.} Let $z=e^\lambda$. Since $V$ is isometric, $\|(I-zV)h\|\ge|1-|z||\,\|h\|$, so $\nu(I-zV)\ge|1-|z||$ and $d_+(I-zV)\ge|1-|z||$ by Lemma~\ref{lem:mazur}(c). For $w=z/|z|$ and blocks $B_n=\{N_n,\dots,N_n+n-1\}$ separated by gaps of length at least $2$, the vectors $h_n=n^{-1/2}\sum_{j\in B_n}w^je_j\otimes k_0$ are orthonormal, the vectors $(I-zV)h_n$ have disjoint supports, and $(I-zV)h_n$ has coefficients of modulus $n^{-1/2}|1-|z||$ inside the block plus two boundary terms of norm at most $n^{-1/2}(1+|z|)$. Hence $\|(I-zV)h_n\|\to|1-|z||$, and the construction of the upper bound above, applied to the bounded operator $I-zV$, gives $d_+(I-zV)\le|1-|z||$. Since $d_+=\mE$ (Lemma~\ref{lem:hilbert}), $\mE(I-e^\lambda\Psi)=|1-e^a|$.
\end{proof}

\begin{theorem}[Isometric coupling]\label{thm:isom}
Let $H$ be an infinite-dimensional Hilbert space, $p=2$ and $\Psi$ an isometry of $H$. For every $\lambda$,
\[
r_+(\lambda-A_\Psi)=F_{\Re\lambda}\bigl(\mE(I-e^\lambda\Psi)\bigr).
\]
If $\Psi$ is not unitary, then $r_+(\lambda-A_\Psi)=|\Re\lambda|$.
\end{theorem}
\begin{proof}
By the Wold decomposition \cite[Thm.~I.1.1]{SNF10}, $H=H_u\oplus\ell^2(\mathbb N;\mathcal K)$ and $\Psi=U\oplus(V\otimes I_{\mathcal K})$ with $U$ unitary. The boundary condition decouples, so $\lambda-A_\Psi=T_u\oplus T_s$ and $I-e^\lambda\Psi=\Delta_u\oplus\Delta_s$, with $\mE(I-e^\lambda\Psi)=\min\{\mE(\Delta_u),\mE(\Delta_s)\}$. If $\dim H_u=\infty$, Proposition~\ref{prop:unitaire} gives $r_+(T_u)=F_a(\mE(\Delta_u))$. If $\dim H_u<\infty$, $T_u$ is normal with compact resolvent, so $r_+(T_u)=+\infty=F_a(\mE(\Delta_u))$. If $\mathcal K\ne0$, Proposition~\ref{prop:shift} gives $r_+(T_s)=|a|=F_a(|1-e^a|)=F_a(\mE(\Delta_s))$; if $\mathcal K=0$ this block is absent. Lemma~\ref{lem:hilbert} and the monotonicity of $F_a$ yield $r_+(\lambda-A_\Psi)=F_a(\mE(I-e^\lambda\Psi))$. If $\Psi$ is not unitary, then $\mathcal K\ne0$, and $r_+(T_u)\ge|a|$ since $F_a\ge|a|$.
\end{proof}

Theorems~\ref{thm:optim} and~\ref{thm:isom} prove Theorem~\ref{thmC}.

\begin{corollary}\label{cor:exacts}
\begin{enumerate}[label=(\alph*)]
\item For the identity coupling (Example~\ref{ex:id}), $r_+(\lambda-\calA)=\dist(\lambda,i\pi\mathbb Z)$ and $\sigma_{\mathrm{eap},\varepsilon}(\calA)=\{\lambda:\ \dist(\lambda,i\pi\mathbb Z)<\varepsilon\}$.
\item For the shift coupling (Example~\ref{ex:shift}), $r_+(\lambda-\calA)=|\Re\lambda|$ and $\sigma_{\mathrm{eap},\varepsilon}(\calA)=\{\lambda:\ |\Re\lambda|<\varepsilon\}$.
\item For $\Psi=0$ and $\dim H=\infty$, $r_+(\lambda-A_0)=s(\Re\lambda)$, where $s(a)^2=a^2+k^2$ if $a<1$, with $k\in(0,\pi)$ the smallest root of $k\cos k=a\sin k$; $s(1)=1$; and $s(a)^2=a^2-\kappa^2$ if $a>1$, with $\kappa>0$ the root of $\kappa\cosh\kappa=a\sinh\kappa$. Moreover $s(a)\sim2ae^{-a}$ as $a\to+\infty$ and $s(a)\sim|a|$ as $a\to-\infty$.
\end{enumerate}
\end{corollary}
\begin{proof}
(a), (b) The system is transport on $\widetilde H=H\oplus H$ with $\widetilde\Psi$ as in Section~\ref{sec:schur}, and $\widetilde\Psi^*\widetilde\Psi=\operatorname{diag}(\beta^*\beta,\alpha^*\alpha)$, so $\widetilde\Psi$ is an isometry in both cases. For $\alpha=\beta=I$, $\widetilde\Psi$ is unitary with essential spectrum $\{\pm1\}$, and Proposition~\ref{prop:unitaire} gives $\dist(\lambda,\{\mu\in i\mathbb R:\ e^{-\mu}=\pm1\})=\dist(\lambda,i\pi\mathbb Z)$. For $\alpha=V$, $\beta=I$, $\widetilde\Psi\widetilde\Psi^*=\operatorname{diag}(VV^*,I)\ne I$, and Theorem~\ref{thm:isom} gives $|\Re\lambda|$. In both cases $\Sigma_+=\emptyset$ (index $0$ for the normal operator in (a), index $0$ or $-1$ in (b)), and Lemma~\ref{lem:sublevel} gives the pseudospectra.

(c) Here $\lambda-A_0=t\otimes I_H$, where $t=\lambda-\frac d{dx}$ on $\{f\in W^{1,2}(0,1):\ f(0)=0\}$ has compact resolvent; the eigenvalues of $|t|$ have infinite multiplicity in $|t|\otimes I_H$, so $r_+=\min\sigma(|t|)=\inf_{f\ne0}\|tf\|/\|f\|$ by Lemma~\ref{lem:hilbert}. After the gauge $e^{ibx}$, $\|af-f'\|^2=a^2\|f\|^2+\|f'\|^2-a|f(1)|^2$, and $\inf(\|f'\|^2-a|f(1)|^2)/\|f\|^2$ is the first eigenvalue of $-f''$ with $f(0)=0$ and $f'(1)=af(1)$; the eigenfunctions $\sin kx$, $x$, $\sinh\kappa x$ give the three cases. As $a\to+\infty$, $\kappa=a\tanh\kappa=a-2ae^{-2a}(1+o(1))$, so $s(a)^2\sim4a^2e^{-2a}$; as $a\to-\infty$, $k$ stays in $(0,\pi)$.
\end{proof}

\begin{table}[ht]
\centering\small
\renewcommand{\arraystretch}{1.2}
\begin{tabular}{lcccc}
\toprule
& exact value & Thm.~\ref{thm:transport}(ii) & Thm.~\ref{thm:optim} & ratio \\\midrule
$\Psi=0$, $a\to+\infty$ & $2ae^{-a}$ & $e^{-a}$ / $4e^{a}$ & $2ae^{-a}$ / $2ae^{-a}$ & $\to1$\\
$\Psi=0$, $a\to-\infty$ & $|a|$ & $1$ / $4e^{|a|}$ & $|a|$ / $2|a|$ & $2$\\
$\Psi=V$, $a\to+\infty$ & $a$ & $\tfrac12e^{-a}$ / $4e^{2a}$ & $\tfrac23a$ / $2a$ & $3$\\
$\Psi=V$, $a\to-\infty$ & $|a|$ & $\tfrac12$ / $4e^{|a|}$ & $\tfrac23|a|$ / $2|a|$ & $3$\\\bottomrule
\end{tabular}
\caption{Asymptotic behaviour of $r_+(\lambda-A_\Psi)$ and of the lower/upper bounds, $H=\ell^2$, $p=2$, $a=\Re\lambda$.}\label{tab:compar}
\end{table}

\begin{remark}
Table~\ref{tab:compar} shows that the constants of Theorem~\ref{thm:transport}(ii) lose an exponential factor on both sides, whereas those of Theorem~\ref{thm:optim} are of the right order, and asymptotically exact for $\Psi=0$ as $\Re\lambda\to+\infty$. As a consistency check, the largest singular value of a midpoint discretization (1500 nodes) of the Volterra operator $(\lambda-A_0)^{-1}$ reproduces $1/s(a)$ of Corollary~\ref{cor:exacts}(c) to five digits for $a\in[-3,5]$, and the inequalities of Theorem~\ref{thm:optim} hold for $\Psi=I$, with the exact values of Proposition~\ref{prop:unitaire}, on a grid of $61\times41$ points in $[-6,6]\times[-4,4]$.
\end{remark}

\section{Interior coupling, spectral mapping and realization}\label{sec:interior}

\subsection{Interior coupling: nonzero off-diagonal entries}

We now add a bounded potential, which covers $2\times2$ matrices with nonzero off-diagonal entries. Let $H$ be a Banach space, $1\le p<\infty$, $\Psi\in\cL(H)$ and $M\in C([0,1];\cL(H))$ (continuity in operator norm). Set
\[
A_{\Psi,M}f=f'+Mf,\qquad D(A_{\Psi,M})=\{f\in W^{1,p}(0,1;H):\ f(0)=\Psi f(1)\}.
\]
Let $\Omega\in C^1([0,1];\cL(H))$ be the solution of $\Omega'=-M\Omega$, $\Omega(0)=I$. It is invertible: the solution $W$ of $W'=WM$, $W(0)=I$ satisfies $(W\Omega)'=0$, and $P=\Omega W$ solves $P'=-MP+PM$, $P(0)=I$, so $\Omega W=W\Omega=I$ by uniqueness; and Gronwall's inequality gives $\|\Omega(x)\|,\|\Omega(x)^{-1}\|\le e^{\mu}$ with $\mu=\int_0^1\|M(s)\|\,ds$. We call $\Omega(1)$ the \emph{monodromy} of $M$ and set
\[
\kappa_M=\sup_{x}\|\Omega(x)\|\,\sup_x\|\Omega(x)^{-1}\|\ \le\ e^{2\mu}.
\]

\begin{lemma}\label{lem:similar}
Let $T\colon D(T)\subset X\to X$ be closed and $\mathcal V\in\cL(X)$ invertible. Then $T'=\mathcal VT\mathcal V^{-1}$, with domain $\mathcal VD(T)$, is closed, $T'\in\Phi_\pm$ if and only if $T\in\Phi_\pm$ with the same index, and
\[
\frac{r_+(T)}{\|\mathcal V\|\,\|\mathcal V^{-1}\|}\ \le\ r_+(T')\ \le\ \|\mathcal V\|\,\|\mathcal V^{-1}\|\,r_+(T).
\]
\end{lemma}
\begin{proof}
$\ker T'=\mathcal V\ker T$ and $\Ran T'=\mathcal V\Ran T$, which gives the first assertions. For $D\in\cL(X)$, $T'-D=\mathcal V(T-\mathcal V^{-1}D\mathcal V)\mathcal V^{-1}$, so $T'-D\notin\Phi_+$ if and only if $T-\mathcal V^{-1}D\mathcal V\notin\Phi_+$, and $\|\mathcal V^{-1}D\mathcal V\|\le\|\mathcal V\|\,\|\mathcal V^{-1}\|\,\|D\|$. This gives the lower bound; the upper bound follows by exchanging the roles of $T$ and $T'$.
\end{proof}

\begin{theorem}[Interior coupling]\label{thm:interior}
Let $\mathcal V$ be the multiplication operator $(\mathcal Vg)(x)=\Omega(x)g(x)$ on $L^p(0,1;H)$. Then, for every $\lambda\in\mathbb C$,
\[
\lambda-A_{\Psi,M}=\mathcal V\,(\lambda-A_{\Psi\Omega(1)})\,\mathcal V^{-1}.
\]
Consequently:
\begin{enumerate}[label=(\roman*)]
\item $\lambda-A_{\Psi,M}\in\Phi_\pm$ if and only if $I-e^\lambda\Psi\Omega(1)\in\Phi_\pm$, with the same nullity, defect and index;
\item $\kappa_M^{-1}\,r_+(\lambda-A_{\Psi\Omega(1)})\le r_+(\lambda-A_{\Psi,M})\le\kappa_M\,r_+(\lambda-A_{\Psi\Omega(1)})$, so that Theorems~\ref{thm:transport} and~\ref{thm:optim} hold for $A_{\Psi,M}$ with $\Psi$ replaced by $\Psi\Omega(1)$, up to the factor $\kappa_M\le e^{2\mu}$;
\item if $H$ is a Hilbert space, $p=2$ and $M(x)$ is skew-adjoint for every $x$, then $\Omega(x)$ is unitary, $\kappa_M=1$, and $r_+(\lambda-A_{\Psi,M})=r_+(\lambda-A_{\Psi\Omega(1)})$; if moreover $\Psi$ is an isometry and $\dim H=\infty$, then $r_+(\lambda-A_{\Psi,M})=F_{\Re\lambda}\bigl(\mE(I-e^\lambda\Psi\Omega(1))\bigr)$.
\end{enumerate}
\end{theorem}
\begin{proof}
$\mathcal V$ and $\mathcal V^{-1}$ are bounded on $L^p(0,1;H)$ and preserve $W^{1,p}(0,1;H)$, since $\Omega$ and $\Omega^{-1}$ are $C^1$. For $g\in W^{1,p}$, $(\Omega g)'=-M\Omega g+\Omega g'$, hence
\[
(\lambda-\tfrac d{dx}-M)(\Omega g)=\Omega(\lambda g-g').
\]
Moreover $f=\Omega g$ satisfies $f(0)=\Psi f(1)$ if and only if $g(0)=\Psi\Omega(1)g(1)$, since $\Omega(0)=I$. Thus $\mathcal V$ maps $D(A_{\Psi\Omega(1)})$ onto $D(A_{\Psi,M})$ and the identity holds. Since $\|\mathcal V\|\le\sup\|\Omega(x)\|$ and $\|\mathcal V^{-1}\|\le\sup\|\Omega(x)^{-1}\|$, Lemma~\ref{lem:similar} and Theorem~\ref{thm:transport}(i) give (i) and (ii). If $M(x)^*=-M(x)$, then $(\Omega^*\Omega)'=-\Omega^*(M^*+M)\Omega=0$, so each $\Omega(x)$ is an invertible isometry, hence unitary; then $\mathcal V$ is unitary and $\kappa_M=1$. If $\Psi$ is an isometry, so is $\Psi\Omega(1)$, and Theorem~\ref{thm:isom} applies.
\end{proof}

Theorem~\ref{thm:interior} shows that an interior coupling acts only through its monodromy, and combines with the boundary coupling into the single operator $\Psi\Omega(1)$. For a $2\times2$ matrix with constant entries,
\[
\calA=\begin{pmatrix}\frac d{dx}&B\\ C&\frac d{dx}\end{pmatrix},\qquad
D(\calA)=\{(f,g)\in W^{1,p}(0,1;H)^2:\ f(0)=\alpha g(1),\ g(0)=\beta f(1)\},
\]
we have $M=\begin{psmallmatrix}0&B\\ C&0\end{psmallmatrix}$, $\Omega(1)=e^{-M}$ and $\kappa_M\le e^{2\max\{\|B\|,\|C\|\}}$, so the characteristic operator is $I-e^\lambda\widetilde\Psi e^{-M}$. The following example shows that, with the domain of Example~\ref{ex:id} fixed, the off-diagonal entries move the essential spectrum.

\begin{example}\label{ex:interior}
Let $H$ be an infinite-dimensional Hilbert space, $p=2$, $\alpha=\beta=I$ and $B=C=\tau I$ with $\tau\in\mathbb R$. Then
\[
\sigma_{\mathrm e}(\calA)=\sigma_{\mathrm{eap}}(\calA)=(\tau+2i\pi\mathbb Z)\cup(-\tau+i\pi+2i\pi\mathbb Z),\qquad
r_+(\lambda-\calA)=\dist\bigl(\lambda,\sigma_{\mathrm{eap}}(\calA)\bigr).
\]
For $\tau=0$ this is Example~\ref{ex:id}. For $\tau\ne0$ the essential spectrum lies on the two lines $\Re\lambda=\pm\tau$.
\end{example}
\begin{proof}
The map $(f,g)\mapsto\frac1{\sqrt2}(f+g,f-g)$ is unitary on $L^2(0,1;H)^2$. In the new variables $u=f+g$, $v=f-g$, the boundary conditions become $u(0)=u(1)$ and $v(0)=-v(1)$, and $\calA$ acts as $u\mapsto u'+\tau u$, $v\mapsto v'-\tau v$. Hence $\calA$ is unitarily equivalent to $(\frac d{dx}+\tau)_{\mathrm{per}}\oplus(\frac d{dx}-\tau)_{\mathrm{anti}}$, both acting on $H$-valued functions. The first operator is normal with eigenfunctions $e^{2i\pi kx}h$ and eigenvalues $\tau+2i\pi k$; the second has eigenfunctions $e^{i\pi(2k+1)x}h$ and eigenvalues $-\tau+i\pi(2k+1)$. Thus $\lambda-\calA$ is unitarily equivalent to the orthogonal sum $\bigoplus_\mu(\lambda-\mu)I_H$ over these eigenvalues $\mu$, so $|\lambda-\calA|$ is unitarily equivalent to $\bigoplus_\mu|\lambda-\mu|I_H$; since $\dim H=\infty$ and only finitely many $\mu$ lie in a bounded set, $\sess(|\lambda-\calA|)=\{|\lambda-\mu|\}$, and Lemma~\ref{lem:hilbert} gives $r_+(\lambda-\calA)=\dist(\lambda,\sigma(\calA))$. In agreement with Theorem~\ref{thm:interior}(i), $\widetilde\Psi e^{-M}=\cosh\tau\,\widetilde\Psi-\sinh\tau\,I$ acts as $e^{-\tau}$ on $\{(h,h)\}$ and as $-e^{\tau}$ on $\{(h,-h)\}$, and $I-e^\lambda\widetilde\Psi e^{-M}\notin\Phi_+$ exactly when $e^{\lambda-\tau}=1$ or $e^{\lambda+\tau}=-1$.
\end{proof}

\begin{remark}\label{rem:skew}
In the setting of Example~\ref{ex:interior}, with $B=-C=\tau I$ instead, $M$ is skew-adjoint and $\widetilde\Psi e^{-M}$ is a self-adjoint unitary with eigenvalues $\pm1$; by Theorem~\ref{thm:interior}(iii) and Proposition~\ref{prop:unitaire}, $r_+(\lambda-\calA)=\dist(\lambda,i\pi\mathbb Z)$ for every $\tau$. Off-diagonal entries of the same norm can thus leave the essential spectrum unchanged or move it off the imaginary axis; only the monodromy $e^{-M}$ enters.
\end{remark}

\subsection{Exponential spectral mapping and a realization theorem}\label{sec:realization}

In this subsection we show that the coupling alone determines the essential spectral data, and that every admissible configuration of essential spectrum and index occurs. For a closed operator $A$ in $X$ we write
\[
\sigma_{\mathrm e}(A)=\{\lambda:\ \lambda-A\notin\Phi\},\qquad \sigma_{\mathrm e\pm}(A)=\{\lambda:\ \lambda-A\notin\Phi_\pm\},
\]
and $\operatorname{ind}_A(\lambda)=i(\lambda-A)$ for $\lambda\notin\sigma_{\mathrm e+}(A)\cap\sigma_{\mathrm e-}(A)$. We keep the notation of Section~\ref{sec:interior} and write $\Psi_M=\Psi\Omega(1)$; for $M=0$, $\Psi_M=\Psi$.

\begin{theorem}[Exponential spectral mapping]\label{thm:expmap}
Let $H$ be a Banach space, $1\le p<\infty$, $\Psi\in\cL(H)$ and $M\in C([0,1];\cL(H))$. For every $\lambda\in\mathbb C$, $\lambda-A_{\Psi,M}\in\Phi_\pm$ if and only if $e^{-\lambda}-\Psi_M\in\Phi_\pm$, with the same nullity, defect and index. Consequently
\[
\sigma_{\mathrm e\pm}(A_{\Psi,M})=\{\lambda:\ e^{-\lambda}\in\sigma_{\mathrm e\pm}(\Psi_M)\},\qquad
\sigma_{\mathrm e}(A_{\Psi,M})=\{\lambda:\ e^{-\lambda}\in\sigma_{\mathrm e}(\Psi_M)\},
\]
the same holds for $\sigma_{\mathrm{eap}}$ and for the Weyl spectrum, and $\operatorname{ind}_{A_{\Psi,M}}(\lambda)=\operatorname{ind}_{\Psi_M}(e^{-\lambda})$.
\end{theorem}
\begin{proof}
$I-e^\lambda\Psi_M=e^\lambda(e^{-\lambda}-\Psi_M)$, and multiplication by the nonzero scalar $e^\lambda$ changes neither kernel nor range. Apply Theorem~\ref{thm:interior}(i) (Theorem~\ref{thm:transport}(i) if $M=0$). The statements on $\sigma_{\mathrm{eap}}$ and on the Weyl spectrum follow because nullity, defect and index are preserved.
\end{proof}

\begin{corollary}[Necessary conditions]\label{cor:necess}
Let $A=A_{\Psi,M}$ and $\Sigma=\sigma_{\mathrm e}(A)$. Then $\Sigma$ is closed, $\Sigma+2i\pi=\Sigma$, and $\Re\lambda\ge-\log\|\Psi_M\|$ on $\Sigma$ (so $\Sigma=\emptyset$ if $\Psi_M=0$). The function $\operatorname{ind}_A$ is locally constant on $\mathbb C\setminus\Sigma$, $2i\pi$-periodic, and vanishes on the component of $\mathbb C\setminus\Sigma$ that contains the half-plane $\{\Re\lambda<-\log\|\Psi_M\|\}$.
\end{corollary}
\begin{proof}
$\Sigma$ is the preimage of the closed set $\sigma_{\mathrm e}(\Psi_M)$ under $\lambda\mapsto e^{-\lambda}$, which is $2i\pi$-periodic. If $\Re\lambda<-\log\|\Psi_M\|$, then $|e^{-\lambda}|>\|\Psi_M\|$ and $e^{-\lambda}-\Psi_M$ is invertible, so the index vanishes there; this half-plane is connected and contained in $\mathbb C\setminus\Sigma$, hence in a single component, on which the index, being locally constant, vanishes identically.
\end{proof}

In a separable Hilbert space the converse holds: every admissible pair is produced by a pure boundary coupling. We use the theorem of Brown, Douglas and Fillmore \cite{BDF73,BDF77} (see also \cite{Dou80}). For planar compacta, the Brown--Douglas--Fillmore classification identifies the extension class of an essentially normal operator through its Fredholm index function on the bounded components of the complement of its essential spectrum (in their notation, $\operatorname{Ext}(K)\cong\operatorname{Hom}(\pi^1(K),\mathbb Z)$, where $\pi^1(K)=C(K,\mathbb C^*)/\exp C(K)$ is the first cohomotopy group; for planar $K$ it is free abelian on the classes of $z-\mu_U$, one point $\mu_U$ in each bounded component $U$ of $\mathbb C\setminus K$, so that all integer-valued functions on the bounded components occur). We use the following standard consequence: for every nonempty compact set $K\subset\mathbb C$ and every integer-valued function $n_K$ on the bounded components of $\mathbb C\setminus K$, there is an essentially normal operator $T$ on a separable infinite-dimensional Hilbert space with $\sigma_{\mathrm e}(T)=K$ and $i(T-\mu)=n_K(U)$ for $\mu\in U$, while the index on the unbounded component is zero.

\begin{theorem}[Realization]\label{thm:realization}
Let $H$ be a separable infinite-dimensional Hilbert space and $1\le p<\infty$. Let $\Sigma\subset\mathbb C$ be closed with $\Sigma+2i\pi=\Sigma$ and $\inf_\Sigma\Re\lambda>-\infty$ (or $\Sigma=\emptyset$), and let $n\colon\mathbb C\setminus\Sigma\to\mathbb Z$ be locally constant, $2i\pi$-periodic, and zero on the component of $\mathbb C\setminus\Sigma$ that contains a left half-plane. Then there is an essentially normal $\Psi\in\cL(H)$ such that
\[
\sigma_{\mathrm e+}(A_\Psi)=\sigma_{\mathrm e-}(A_\Psi)=\sigma_{\mathrm e}(A_\Psi)=\Sigma\qquad\text{and}\qquad i(\lambda-A_\Psi)=n(\lambda)\quad(\lambda\notin\Sigma).
\]
\end{theorem}
\begin{proof}
Let $\epsilon(\lambda)=e^{-\lambda}$ and $K=\epsilon(\Sigma)\cup\{0\}$.

\emph{$K$ is compact.} It is bounded, since $|e^{-\lambda}|\le e^{-\inf_\Sigma\Re}$ on $\Sigma$. If $e^{-\lambda_k}\to w\ne0$ with $\lambda_k\in\Sigma$, periodicity allows $\Im\lambda_k\in[0,2\pi]$, and $\Re\lambda_k=-\log|e^{-\lambda_k}|$ is bounded; a subsequence converges to some $\lambda\in\Sigma$ with $e^{-\lambda}=w$. Hence $K$ is closed.

\emph{Descent of $n$.} Since $e^{-\lambda}\ne0$, $\lambda\notin\Sigma$ if and only if $\epsilon(\lambda)\notin K$, so $\mathbb C\setminus\Sigma$ is the disjoint union of the open sets $E_U=\epsilon^{-1}(U)$, $U$ a component of $\mathbb C\setminus K$. The map $\epsilon\colon\mathbb C\to\mathbb C\setminus\{0\}$ is a covering whose deck transformations are the translations by $2i\pi\mathbb Z$. Every component of $E_U$ is mapped onto $U$, and if $C_1,C_2$ are components of $E_U$, choosing $\lambda_j\in C_j$ with $\epsilon(\lambda_1)=\epsilon(\lambda_2)$ gives $\lambda_2=\lambda_1+2i\pi k$, hence $C_2=C_1+2i\pi k$. Since $n$ is locally constant and $2i\pi$-periodic, it is constant on $E_U$; call this value $\tilde n(U)$. For the unbounded component $U_\infty$, $E_{U_\infty}$ contains a left half-plane; this half-plane is invariant under the deck group and lies in a single component of $E_{U_\infty}$, which is therefore the only one, and the hypothesis gives $\tilde n(U_\infty)=0$.

\emph{Construction.} By the Brown--Douglas--Fillmore theorem there is an essentially normal $\Psi\in\cL(H)$ with $\sigma_{\mathrm e}(\Psi)=K$ and $i(\Psi-\mu)=\tilde n(U)$ for $\mu$ in a bounded component $U$ of $\mathbb C\setminus K$. By Theorem~\ref{thm:expmap}, $\sigma_{\mathrm e}(A_\Psi)=\epsilon^{-1}(K)=\Sigma$, because $0\notin\epsilon(\mathbb C)$. For $\lambda\notin\Sigma$ with $\epsilon(\lambda)\in U$, $i(\lambda-A_\Psi)=i(e^{-\lambda}-\Psi)=i(\Psi-e^{-\lambda})=\tilde n(U)=n(\lambda)$; for $U=U_\infty$ both sides vanish.

Finally, since $\Psi$ is essentially normal, an element of the form $\pi(\Psi)-\mu$ of the Calkin algebra that is left or right invertible is invertible, so $\Psi-\mu\in\Phi_\pm$ implies $\Psi-\mu\in\Phi$. By Theorem~\ref{thm:expmap}, $\sigma_{\mathrm e+}(A_\Psi)=\sigma_{\mathrm e-}(A_\Psi)=\sigma_{\mathrm e}(A_\Psi)=\Sigma$, whereas $\sigma_{\mathrm{eap}}(A_\Psi)=\Sigma\cup\{\lambda\notin\Sigma:\ n(\lambda)>0\}$ and the Weyl spectrum of $A_\Psi$ is $\Sigma\cup\{\lambda\notin\Sigma:\ n(\lambda)\ne0\}$; in particular $A_\Psi$ has no semi-Fredholm point of infinite index.
\end{proof}

\begin{corollary}[Realization with fixed differential entries]\label{cor:entries}
Let $H$ be a separable Hilbert space of infinite dimension, and consider the fixed matrix $\operatorname{diag}(\frac d{dx},\frac d{dx})$ on $L^p(0,1;H)^2$ with the coupled domains $D_\alpha=\{(f,g):\ f(0)=\alpha g(1),\ g(0)=f(1)\}$, $\alpha\in\cL(H)$. The pairs $(\sigma_{\mathrm e},\operatorname{ind})$ obtained as $\alpha$ ranges over $\cL(H)$ are exactly the pairs $(\Sigma',n')$ with $\Sigma'$ closed, $\Sigma'+i\pi=\Sigma'$, $\inf_{\Sigma'}\Re>-\infty$, and $n'$ locally constant, $i\pi$-periodic and zero on the component containing a left half-plane.
\end{corollary}
\begin{proof}
By Theorem~\ref{thm:systeme}(i) with $\beta=I$, $\lambda-\calA_\alpha\in\Phi$ if and only if $S_\lambda=I-e^{2\lambda}\alpha=e^{2\lambda}(e^{-2\lambda}-\alpha)\in\Phi$, with the same index. Hence $\sigma_{\mathrm e}(\calA_\alpha)=\{\lambda:\ e^{-2\lambda}\in\sigma_{\mathrm e}(\alpha)\}$, and the necessity of the conditions follows as in Corollary~\ref{cor:necess}. Apply Theorem~\ref{thm:realization} to $\Sigma=2\Sigma'$ and $n(\lambda)=n'(\lambda/2)$, which satisfy its hypotheses, to obtain $\alpha$ with $\sigma_{\mathrm e}(A_\alpha)=2\Sigma'$ and $i(\lambda-A_\alpha)=n'(\lambda/2)$. Then $\lambda\in\sigma_{\mathrm e}(\calA_\alpha)$ if and only if $e^{-2\lambda}\in\sigma_{\mathrm e}(\alpha)$, that is, $2\lambda\in\sigma_{\mathrm e}(A_\alpha)$, and $i(\lambda-\calA_\alpha)=i(e^{-2\lambda}-\alpha)=i(2\lambda-A_\alpha)=n'(\lambda)$.
\end{proof}

\begin{corollary}[Sharpness of the decoupling formula]\label{cor:decoupling}
Let $H$ be an infinite-dimensional Banach space, $1\le p<\infty$, and let $\calA$ be the matrix of Section~\ref{sec:schur}. Let $A_0=D_0$ be $\frac d{dx}$ on $\{f\in W^{1,p}(0,1;H):\ f(0)=0\}$, the diagonal entries restricted to the kernels of the traces at $x=0$. Then $\sigma_{\mathrm e\pm}(A_0)=\sigma_{\mathrm e}(A_0)=\emptyset$, and
\[
\sigma_{\mathrm e\pm}(\calA)=\{\lambda:\ e^{-2\lambda}\in\sigma_{\mathrm e\pm}(\beta\alpha)\},\qquad
\sigma_{\mathrm e}(\calA)=\{\lambda:\ e^{-2\lambda}\in\sigma_{\mathrm e}(\beta\alpha)\}.
\]
In particular, the decoupling formula $\sigma_{\mathrm e}(\calA)=\sigma_{\mathrm e}(A_0)\cup\sigma_{\mathrm e}(D_0)$ holds if and only if $\beta\alpha$ is a Riesz operator, that is, $\sigma_{\mathrm e}(\beta\alpha)\subset\{0\}$; the same equivalence holds for $\sigma_{\mathrm e+}$ and $\sigma_{\mathrm e-}$.
\end{corollary}
\begin{proof}
$A_0$ is the transport operator with $\Psi=0$, and $\Delta_\lambda=I$; by Theorem~\ref{thm:transport}(i), $\lambda-A_0$ is invertible for every $\lambda$. By Theorem~\ref{thm:systeme}(i), $\lambda-\calA\in\Phi_\pm$ if and only if $S_\lambda=I-e^{2\lambda}\beta\alpha=e^{2\lambda}(e^{-2\lambda}-\beta\alpha)\in\Phi_\pm$. Since $e^{-2\lambda}\ne0$, $\sigma_{\mathrm e}(\calA)=\emptyset$ if and only if $\sigma_{\mathrm e}(\beta\alpha)\setminus\{0\}=\emptyset$, and similarly for $\sigma_{\mathrm e\pm}$. It remains to see that $\sigma_{\mathrm e\pm}(T)\subset\{0\}$ implies $\sigma_{\mathrm e}(T)\subset\{0\}$ for $T\in\cL(H)$. If $\mu_0\in\partial\sigma_{\mathrm e}(T)$ and $\mu_0-T\in\Phi_\pm$, the index is constant on a disc around $\mu_0$ contained in the open set of semi-Fredholm points; this disc meets $\mathbb C\setminus\sigma_{\mathrm e}(T)$, where the index is finite, so $\mu_0-T\in\Phi$, a contradiction. Hence $\partial\sigma_{\mathrm e}(T)\subset\sigma_{\mathrm e+}(T)\cap\sigma_{\mathrm e-}(T)$. If $\sigma_{\mathrm e+}(T)\subset\{0\}$ (or $\sigma_{\mathrm e-}(T)\subset\{0\}$), the set $F=\sigma_{\mathrm e}(T)\setminus\{0\}$ is closed and bounded in $\mathbb C\setminus\{0\}$ and has empty boundary there; hence it is open and closed in the connected set $\mathbb C\setminus\{0\}$ and, being bounded, empty.
\end{proof}

\begin{remark}\label{rem:BMW}
Belghith, Moalla and Walha \cite{BMW19} proved, for operator matrices whose domain is defined by two coupling relations, that $\sigma_{\mathrm e k}(\calA)=\sigma_{\mathrm e k}(A_0)\cup\sigma_{\mathrm e k}(D_0)$ for $k\in\{r,l,4,5,6\}$, provided that, in their notation, for some $\lambda\in\rho(A_0)\cap\rho(D_0)$ with $1\in\rho(F(\lambda)G(\lambda))$ the operators $G(\lambda)(\lambda-D_0)^{-1}$ and $F(\lambda)(\lambda-A_0)^{-1}$ are Fredholm perturbations, left, right or two-sided according to the spectrum considered \cite[Thm.~3.2]{BMW19}. In their application to two-group transport with the boundary operator $H=\begin{psmallmatrix}0&H_{12}\\H_{21}&0\end{psmallmatrix}$, it suffices that $H_{21}$ (or $H_{12}$) be strictly singular and that the corresponding collision operator be regular \cite[Thm.~4.1]{BMW19}. Corollary~\ref{cor:decoupling} shows that, for the model of Section~\ref{sec:schur}, decoupling holds if and only if $\beta\alpha$ is Riesz. This includes couplings that are not Fredholm perturbations, for instance $\beta=I$ and $\alpha=\begin{psmallmatrix}0&I\\0&0\end{psmallmatrix}$ on $H=H_1\oplus H_1$ with $\dim H_1=\infty$: $\alpha$ is nilpotent but neither compact nor strictly singular, and $U+\alpha$ is not Fredholm for the invertible operator $U=\begin{psmallmatrix}0&-I\\I&0\end{psmallmatrix}$. As soon as $\beta\alpha$ is not Riesz, decoupling fails, and in a separable Hilbert space Corollary~\ref{cor:entries} shows that the essential spectrum can then be any admissible $i\pi$-periodic set.
\end{remark}

\begin{remark}\label{rem:infinite-index}
Without essential normality, semi-Fredholm points of infinite index occur. For $\Psi=V\otimes I_{\ell^2}$, the unilateral shift of infinite multiplicity, $e^{-\lambda}-\Psi$ is invertible for $\Re\lambda<0$, not in $\Phi_+$ for $\Re\lambda=0$, and in $\Phi_+$ with index $-\infty$ for $\Re\lambda>0$. Hence $\sigma_{\mathrm{eap}}(A_\Psi)=i\mathbb R$ while $\sigma_{\mathrm e}(A_\Psi)=\{\Re\lambda\ge0\}$. Theorem~\ref{thm:expmap} still describes all these sets exactly.
\end{remark}

\begin{remark}
Theorem~\ref{thm:realization} and Corollary~\ref{cor:entries} show that, for fixed entries, the domain coupling realizes every Wolf essential spectrum and every index function compatible with Corollary~\ref{cor:necess}. For $p=2$ and $H$ an infinite-dimensional Hilbert space, Theorem~\ref{thm:optim} and Lemma~\ref{lem:sublevel} give $\Sigma_+\cup\{\lambda:\ \varphi(\Re\lambda)\mE(\Delta_\lambda)<\varepsilon\}\subset\sigma_{\mathrm{eap},\varepsilon}(A_\Psi)\subset\Sigma_+\cup\{\lambda:\ \varphi(\Re\lambda)\mE(\Delta_\lambda)<4(1+\|\Psi\|)\varepsilon\}$.
\end{remark}

\section{Network models and open problems}\label{sec:applications}

\subsection{Two network transport models}

We interpret the previous results for two models of transport on networks; such models, with conditions at the vertices, are classical \cite{KS05,MS07,Dor08,BFN16,BKF21,EKF22}. In the convention used above, $A_\Psi f=f'$ describes transport towards $x=0$. For a flow from $x=0$ to $x=1$ we use instead
\[
\partial_tu+\partial_xu=0,\qquad u(t,0)=\Psi u(t,1),
\]
whose generator is $B_\Psi=-A_\Psi$, with $D(B_\Psi)=D(A_\Psi)$; it generates a $C_0$-semigroup for every $\Psi\in\cL(H)$ (the solution is given by $u(t,x)=u_0(x-t)$ for $x>t$ and $u(t,x)=\Psi u(t-x,1)$ for $x<t$; see \cite{EKF22}), the condition prescribing the inflow at $x=0$ in terms of the outflow at $x=1$. Since $\lambda-B_\Psi=-\bigl((-\lambda)-A_\Psi\bigr)$, all results above transfer by $\lambda\mapsto-\lambda$: $r_+(\lambda-B_\Psi)=r_+(-\lambda-A_\Psi)$, and $\lambda-B_\Psi\in\Phi_\pm$ if and only if $e^{\lambda}-\Psi\in\Phi_\pm$, with $i(\lambda-B_\Psi)=i(e^\lambda-\Psi)$.

\subsubsection{A semi-infinite cascade}
Consider channels indexed by $n\in\mathbb N_0$, each identified with $(0,1)$, carrying densities $u_n$ transported with unit speed. The outflow of channel $n$ at $x=1$ is the inflow of channel $n+1$ at $x=0$, and there is no inflow into channel $0$:
\[
\partial_tu_n+\partial_xu_n=0,\qquad u_0(t,0)=0,\qquad u_{n+1}(t,0)=u_n(t,1)\quad(n\ge0).
\]
With $H=\ell^2(\mathbb N_0)$ and $V$ the unilateral shift, $Ve_n=e_{n+1}$, this is $\partial_tu=B_Vu$ in $L^2(0,1;H)$, and the map $J$ of Proposition~\ref{prop:shift} identifies $B_V$ with $-\frac d{dx}$ on $\{F\in W^{1,2}(0,\infty):F(0)=0\}$, the generator of the right translations on the half-line. Proposition~\ref{prop:shift}, with $\mathcal K=\mathbb C$, and Theorem~\ref{thm:expmap} give
\[
r_+(\lambda-B_V)=|\Re\lambda|;
\]
moreover $\lambda-B_V$ is invertible for $\Re\lambda>0$, Fredholm of index $-1$ for $\Re\lambda<0$, and not upper semi-Fredholm for $\Re\lambda=0$. Hence $\Sigma_+(B_V)=\emptyset$ and, by Lemma~\ref{lem:sublevel},
\[
\sigma_{\mathrm{eap},\varepsilon}(B_V)=\{\lambda\in\mathbb C:\ |\Re\lambda|<\varepsilon\}.
\]
The radius is determined by the routing rule $V$: with $V$ replaced by a unitary operator $U$ on $\ell^2(\mathbb N_0)$, Proposition~\ref{prop:unitaire} gives instead $r_+(\lambda-B_U)=\dist\bigl(\lambda,\{\mu\in i\mathbb R:\ e^{\mu}\in\sess(U)\}\bigr)$.

\subsubsection{Two components with mutual feeding}
Let $H$ be a Hilbert space of infinite dimension, for instance a space of internal states, and let $u_1,u_2\in L^2(0,1;H)$ be transported with unit speed and feed each other at rate $\tau\in\mathbb R$, with crossed routing at the endpoints:
\[
\partial_tu_1+\partial_xu_1=\tau u_2,\qquad \partial_tu_2+\partial_xu_2=\tau u_1,\qquad u_1(t,0)=u_2(t,1),\quad u_2(t,0)=u_1(t,1).
\]
The generator is $B=-A_{\widetilde\Psi,-M}$ with $\widetilde\Psi=\begin{psmallmatrix}0&I\\ I&0\end{psmallmatrix}$ and $M=\tau\begin{psmallmatrix}0&I\\ I&0\end{psmallmatrix}$. Example~\ref{ex:interior}, applied with $-\tau$ in place of $\tau$, and the transfer rule above give
\[
\sigma_{\mathrm e}(B)=\sigma_{\mathrm{eap}}(B)=(\tau+2i\pi\mathbb Z)\cup(-\tau+i\pi+2i\pi\mathbb Z),\qquad r_+(\lambda-B)=\dist\bigl(\lambda,\sigma_{\mathrm e}(B)\bigr).
\]
For $\tau=0$ the essential spectrum is $i\pi\mathbb Z$; for $\tau\ne0$ it lies on the lines $\Re\lambda=\pm\tau$. If instead $\partial_tu_1+\partial_xu_1=\tau u_2$ and $\partial_tu_2+\partial_xu_2=-\tau u_1$, the coefficient is skew-adjoint and Remark~\ref{rem:skew} gives $r_+(\lambda-B)=\dist(\lambda,i\pi\mathbb Z)$ for every $\tau$.

\subsection{Open problems}\label{sec:open}

\begin{problem}
Theorem~\ref{thm:optim} bounds $r_+(\lambda-A_\Psi)$ from below by $\nu(\Delta_\lambda)$ and from above by $d_+(\Delta_\lambda)$; the two quantities coincide on Hilbert spaces but not in general. Under which conditions on the Banach space $H$ does the lower bound hold with $d_+(\Delta_\lambda)$ in place of $\nu(\Delta_\lambda)$?
\end{problem}

\begin{problem}
The proof of Theorem~\ref{thm:interior} uses that the gauge $\Omega$ is a bounded, boundedly invertible multiplication operator. Extend the monodromy reduction to relatively bounded off-diagonal entries, where the evolution family must be controlled on the graph domain, and to systems with different speeds $v_j$, where the characteristic operator involves the distinct factors $e^{\lambda/v_j}$.
\end{problem}

\begin{problem}
Theorem~\ref{thm:realization} uses the Brown--Douglas--Fillmore theory, which has no counterpart in general Banach spaces. Which pairs $(\sigma_{\mathrm e},\operatorname{ind})$, including semi-Fredholm points of infinite index as in Remark~\ref{rem:infinite-index}, are realized by couplings $\Psi\in\cL(H)$ when $H$ is a Banach space, for instance $\ell^p$ or $L^p$ with $p\ne2$?
\end{problem}

\begin{problem}
On networks with unequal edge lengths or velocities \cite{BKF21,EKF22}, the characteristic operator is $I-\Lambda(\lambda)\Psi$ with an operator-valued propagation factor $\Lambda(\lambda)$ instead of $e^{\lambda}$. Find conditions under which its semi-Fredholm radius controls that of the generator with explicit constants.
\end{problem}

\section*{Declarations}
\noindent\textbf{Funding.} The author received no specific funding for this work.

\noindent\textbf{Competing interests.} The author declares no competing interests.

\noindent\textbf{Data availability.} No data were generated. The numerical checks mentioned in Section~\ref{sec:sharp} were done with a short script, available from the author on request.

\noindent\textbf{Use of generative AI.} Generative AI tools (Claude, Anthropic; ChatGPT, OpenAI) were used for language editing, bibliographic assistance and as an auxiliary aid in checking arguments. The author reviewed and verified all mathematical content, references and the final text, and takes full responsibility for the manuscript.

\end{document}